\documentclass{amsart}
\usepackage{amsmath,amsthm,amsfonts,amssymb,xcolor}
\usepackage{enumitem,needspace,mathrsfs}
\usepackage[bookmarksnumbered,colorlinks,linkcolor=blue,citecolor=blue,urlcolor=black]{hyperref}
\makeatletter
\@namedef{subjclassname@2020}{\textup{2020} Mathematics Subject Classification}
\makeatother

\newtheorem{thm}{Theorem}[section]
\newtheorem{lem}{Lemma}[section]
\newtheorem{cor}{Corollary}[section]
\theoremstyle{definition}
\newtheorem{dfn}{Definition}[section]
\theoremstyle{remark}
\newtheorem{rem}{Remark}[section]
\numberwithin{equation}{section}
\DeclareMathOperator{\Var}{Var}
\DeclareMathOperator{\osc}{osc}
\DeclareMathOperator{\diam}{diam}
\newcommand{\M}{\widetilde M}
\newcommand{\C}{\mathcal C}
\newcommand{\R}{\mathbb R}

\allowdisplaybreaks[1]
\hypersetup{pdftitle={Variational Estimates for the Uncentered Hardy\textendash{}Littlewood Maximal Operator on Finite Graphs},pdfauthor={Shengzhe Lu and Fayou Zhao}}

\begin{document}
\title[Variation of the uncentered maximal operator]{Variational Estimates for the Uncentered Hardy--Littlewood Maximal Operator on~Finite~Graphs}
\author[S. Lu and F. Zhao]{Shengzhe Lu and Fayou Zhao$^*$}
\address[Shengzhe Lu]{Department of Mathematics, Shanghai University, Shanghai 200444, P.R. China}
\email{lushengzhe@shu.edu.cn}
\address[Fayou Zhao]{Newtouch Center for Mathematics of Shanghai University, Department of Mathematics, Shanghai University, Shanghai 200444, P.R. China}
\email{fyzhao@shu.edu.cn}
\thanks{The research was supported by National Natural Science Foundation of China (Grant No. 11971295).\\
$\ast$ Corresponding author.}
\date{}
\begin{abstract}
Sharp $p$-variation bounds are obtained for the uncentered Hardy--Littlewood maximal operator on finite connected simple graphs. Among graphs of odd order $n\ge5$, the complete graph uniquely minimizes the variation constant if $0<pn\log n\le1/2$. At even order $n\ge4$, deleting a perfect matching from the complete graph gives the unique minimizer if $0<pn\log n\le2/3$. As the order tends to infinity, the minimum tends to one uniformly for $0<p\le1$. The optimal order of growth of the maximum is obtained for every $p$. The real extremizers are determined on complete graphs, cocktail party graphs and stars for all $p$, and on paths for $0<p\le1$ and $p=\infty$.
\end{abstract}
\maketitle

\section{Introduction}\label{sec 1}
Let $G=(V,E)$ be a finite connected simple undirected graph with $n\ge2$ vertices. We denote the class of all such graphs, up to isomorphism, by $\mathscr G_n$. The distance $d_G(x,y)$ is the length of a shortest path joining $x$ and $y$. For $x\in V$ and a nonnegative integer $r$, let
\[
 B_G(x,r)=\{y\in V:d_G(x,y)\le r\}.
\]
We equip $V$ with counting measure. For $f:V\to\R$, the centered Hardy--Littlewood maximal operator on $G$ is defined by
\[
 M_G f(x)=\max_{r\ge0}\frac{1}{|B_G(x,r)|}
                    \sum_{y\in B_G(x,r)}|f(y)|.
\]
Every ball of radius at least the diameter of $G$ coincides with $V$.

Soria and Tradacete~\cite[Theorem~3.1]{ST} proved that for $0<p\le1$,
\[
 \left(1+\frac{n-1}{n^p}\right)^{1/p}
 \le \|M_G\|_{\ell^p(G)\to\ell^p(G)}
 \le \left(1+\frac{n-1}{2^p}\right)^{1/p}.
\]
The lower bound is attained only by the complete graph and the upper bound only by the star. Xiang and Zhao~\cite{XZ} obtained sharp mixed norm estimates for fractional maximal operators. For results on directed graphs and spherical averages, see Lu and Zhao~\cite{LuZD} and Lu, Shen and Zhao~\cite{LSZ}.

Allowing the center of the ball to vary gives the uncentered maximal operator
\[
 \M_G f(x)=\max_{\substack{z\in V,\,r\ge0\\x\in B_G(z,r)}}
             \frac{1}{|B_G(z,r)|}\sum_{y\in B_G(z,r)}|f(y)|.
\]
On a complete graph both operators use only the singleton $\{x\}$ and the whole graph. On a star, the ball of radius one centered at a leaf contains just that leaf and the center of the star. The uncentered operator can use this two-point ball at either vertex.

For $0<p<\infty$, we follow~\cite{GKM,LX} and define the $p$-variation of $f$ by
\[
 \Var_p(f)=\left(\sum_{\{u,v\}\in E}|f(u)-f(v)|^p\right)^{1/p}.
\]
Each edge is counted once. For $p=\infty$, we set
\[
 \Var_\infty(f)=\max_{\{u,v\}\in E}|f(u)-f(v)|.
\]
For $0<p\le\infty$, we seek the least $C$ such that every $f:V\to\R$ satisfies
\[
 \Var_p(\M_G f)\le C\Var_p(f).
\]

The corresponding question on the real line goes back to the endpoint derivative estimate of Tanaka~\cite{Tanaka} for the uncentered maximal operator. Aldaz and P\'erez L\'azaro~\cite{AP} obtained the sharp variation inequality on an interval. Bober, Carneiro, Hughes and Pierce~\cite{BCHP} proved the corresponding sharp inequality on the integers (see also the correction~\cite{BCHKP}).

On finite graphs, Liu and Xue~\cite{LX} established variation inequalities for the centered maximal operator on graphs of small order and conjectured the best constant on complete graphs. Gonz\'alez-Riquelme and Madrid~\cite{GRM1,GRM2} obtained sharp estimates on complete graphs and stars. The complete graph problem was subsequently settled by Gonz\'alez-Riquelme, Kova\v{c} and Madrid~\cite{GKM}. For two-sided estimates on general graphs in the centered setting, see~\cite{LuZF,LuZ}. Wang and Zhao~\cite{WZ} obtained sharp norm and variation estimates for the Hardy operator on complete graphs, stars and paths.

For the uncentered maximal operator, Liu, Lian and Wang~\cite[Theorem~1.4]{LLW} obtained the sharp variation inequality on stars for $n\ge4$ and $0<p\le1$. Here we consider how the best variation constant depends on the graph. Which graphs of a given order minimize this constant? How fast can it grow with the order of the graph? For a fixed graph, which functions attain equality?

Section~\ref{sec 2} introduces notation and gives preliminary results. In Section~\ref{sec 3} we obtain two-sided estimates for general graphs, identify the minimizing graphs for small exponents and determine the asymptotic behavior of the smallest and largest constants.

Section~\ref{sec 4} characterizes the extremizers on complete graphs. Section~\ref{sec 5} treats the complete graph minus a perfect matching, which occurs in the minimization problem of Section~\ref{sec 3}. Section~\ref{sec 6} gives the sharp constants and all extremizers on stars. Finally, Section~\ref{sec 7} treats paths for small exponents and for the maximum edge difference.

\section{Preliminaries}\label{sec 2}
Throughout the paper $G=(V,E)$ is a finite connected simple undirected graph of order $n=|V|\ge2$. We write $x\sim y$ for adjacency, $E(H)$ for the edge set of a graph or path $H$, and
\[
 \deg(v)=|\{w:w\sim v\}|,\quad
 \delta(G)=\min_{v\in V}\deg(v),\quad
 D=\diam(G)=\max_{u,v\in V}d_G(u,v),
\]
where $d_G$ is the length of a shortest path. Write $K_n,S_n,P_n$ for the complete graph, star and path. At even order $n\ge4$, $J_n$ is obtained from $K_n$ by deleting a perfect~matching.
All logarithms are natural. We write $a\asymp b$ if $cb\le a\le Cb$ for positive absolute constants $c,C$. A subscript indicates permitted dependence.

\begin{dfn}\label{dfn 2-1}
Let $\mathcal B(G)$ be the family of all distinct balls $B_G(z,r)$ with $z\in V$ and $r\in\{0,\ldots,D\}$. For $f:V\to\R$ and $x\in V$, the uncentered maximal function~\cite{GRM1,LLW} is given by
\[
 \M_G f(x)=\max_{\substack{B\in\mathcal B(G)\\x\in B}}
            \frac{1}{|B|}\sum_{y\in B}|f(y)|.
\]
\end{dfn}
On a fixed graph write $\M=\M_G$ and $f_v=f(v)$. Let $\mathbf 1_A$ be the indicator of $A\subseteq V$ and $\delta_v=\mathbf 1_{\{v\}}$.
We also use
\[
 \sigma_f=\sum_{v\in V}f_v,\qquad m_f=\frac1n\sum_{v\in V}f_v,\qquad
 \osc(f)=\max_V f-\min_V f,\qquad t_+=\max\{t,0\}.
\]

\begin{dfn}\label{dfn 2-2}
Choose an orientation of each edge of $G$. For an edge $e$ directed from $u$ to $v$, let $df(e)=f_v-f_u$. For $0<p\le\infty$, we have $\Var_p(f)=\|df\|_{\ell^p(E)}$ independently of the orientation. We define
\[
 \C_{G,p}=\sup_{\Var_p(f)>0}\frac{\Var_p(\M_G f)}{\Var_p(f)},\qquad 1/\infty=0 .
\]
An extremizer is a nonconstant real function attaining this supremum.
\end{dfn}

\begin{lem}\label{lem 2-1}
The supremum in Definition~\ref{dfn 2-2} is attained by a function with $\min f=0$ and $\max f=1$. A real function $f$ is an extremizer precisely when $|f|$ is an extremizer and $\Var_p(|f|)=\Var_p(f)$. For finite $p$ the latter equality is equivalent to $f_x f_y\ge0$ on every edge $\{x,y\}$.
\end{lem}
\begin{proof}
Let $h=|f|$. Since $\M f=\M h$ and $\Var_p(h)\le\Var_p(f)$, the positive supremum (test a point mass) is unchanged on restricting to $h\ge0$. Thus $f$ is extremal precisely when $h$ is extremal and the two variations coincide. For finite $p$ this means $\big||f_x|-|f_y|\big|=|f_x-f_y|$ on each edge, equivalently $f_xf_y\ge0$.

Replacing nonconstant $h$ by $(h-\min h)/\osc(h)$ preserves the quotient~\cite{GRM2,LuZ}. On this compact normalized class the denominator is positive by connectedness, so the maximum is attained.
\end{proof}

For $X\subseteq V$ let $G[X]$ be the induced subgraph. For disjoint $X,Y\subseteq V$ set
\[
 E(X,Y)=\{\{x,y\}\in E:x\in X,\ y\in Y\},\qquad
 \partial_E X=E(X,V\setminus X).
\]
A cut in a graph of order $k$ has at most $\lfloor k^2/4\rfloor$ edges.
Call a set \emph{covered} if it lies in a ball of size $m=\delta(G)+1$.
Such balls are precisely the closed neighborhoods $B_G(z,1)$ with $\deg(z)=\delta(G)$.

\begin{lem}\label{lem 2-2}
Let $n\ge3$ and exclude $K_n$ and, for even $n$, $J_n$. Let $t+1$ be the least size in $\{2,\ldots,m\}$ for which some set is not covered. There is a $t$-set $A$ such that
\[
 X=\bigcup_{\substack{B\in\mathcal B(G),\ |B|=m\\ A\subset B}}(B\setminus A),
 \qquad Y=V\setminus(A\cup X)
\]
satisfy $E(X,Y)\ne\varnothing$. Let $g=\M\mathbf 1_A$. For $x\in X$ and $y\in Y$,
\[
 g_x=t/m,\qquad g_y\le t/(m+1).
\]
In particular, the drops on $\partial_E A$ are at least $1/(n-1)$, with at least one strict inequality if $|\partial_E A|=\lfloor n^2/4\rfloor$.
\end{lem}
\begin{proof}
First, $t$ exists. If $m\le n-2$, there are $\binom nm>n$ sets of size $m$ and at most $n$ balls of that size. If $m=n-1$, the missing edges form a nonempty matching. Each ball of size $m$ omits a matched vertex. Deleting an unmatched vertex from $V$ therefore gives an uncovered set.

Both covered and uncovered $(t+1)$-sets occur. Since exchanges along edges of a connected graph connect all sets of a given size~\cite{Tokens}, some exchange replaces $x$ by $y\sim x$ and changes a covered $A\cup\{x\}$ to an uncovered $A\cup\{y\}$. Thus $xy\in E(X,Y)$.

On $X$ a smallest ball contains all $t$ ones. At $y\in Y$, a ball of size $m$ contains at most $t-1$ ones and a larger ball has size at least $m+1$. Hence
\[
 g_y\le\max\{(t-1)/m,t/(m+1)\}=t/(m+1)<t/m.
\]
Since $g=1$ on $A$, the cut drops are at least $1-t/m\ge1/(n-1)$.
A cut of size $\lfloor n^2/4\rfloor$ contains all pairs across it, including an edge to $Y$.
\end{proof}

\begin{lem}\label{lem cuts}
Let $\kappa(G)=\max_{A\subseteq V}|\partial_E A|$ and $\lambda(G)=\min_{\varnothing\ne A\subsetneq V}|\partial_E A|$. For any $h:V\to\R$ and nonempty set $F$ of edges, let $b=\max_{e\in F}|dh(e)|$. Then
\[
 \sum_{e\in F}|dh(e)|\le b\max_{A\subseteq V}|F\cap\partial_E A|.
\]
In particular, for $0<p\le1$, if $\min h=0$ and $\max h=1$, then $\Var_p(h)^p\ge\lambda(G)$.
\end{lem}
\begin{proof}
Assume $b>0$. For $0\le t<b$, let $A_t=\{v:\lfloor(h_v-t)/b\rfloor\in2\mathbb Z\}$. An edge in $F$ crosses this cut precisely when a point $t+jb$, $j\in\mathbb Z$, lies between its two values, excluding the smaller and including the larger. The set of such $t$ has length $|dh(e)|$. Integrating the number of crossing edges proves the estimate. The case $b=0$ is immediate. For the last assertion, the level-set formula~\cite{SB,Tillich} gives
\[
 \Var_p(h)^p\ge\Var_1(h)
 =\int_0^1 |\partial_E\{v:h_v>t\}|\,dt\ge\lambda(G).
\]
\end{proof}

\Needspace{7\baselineskip}
On $K_n$ the only balls containing a vertex are its singleton and $V$. Hence the centered and uncentered operators coincide. For $n\ge2$ and $0<p\le\infty$, the sharp variation estimate on complete graphs~\cite{LuZ} gives
\begin{equation}\label{eq:complete-known}
 \C_{K_n,p}=\frac{n-1}{n}.
\end{equation}
For $n\ge3$ and finite $p$, see also~\cite[Theorem~1]{GKM}.

\Needspace{6\baselineskip}
In Sections~\ref{sec 4} and~\ref{sec 5} we use the following inequality of Gonz\'alez-Riquelme, Kova\v{c} and Madrid~\cite[Proposition~6]{GKM}.
\begin{lem}\label{lem 2-6}
Let $0<p<1$, $h,\ell\ge1$ be integers, $N=h+\ell+1$, and let $x_i\ge0$, $y_j\ge u\ge0$ satisfy
\[
 \sum_{j=1}^{\ell}y_j=\sum_{i=1}^h x_i+Nu .
\]
Then
\[
 \sum_{i=1}^h x_i^p+\ell u^p
 \le\left(1-\frac1N\right)^p
 \left(\sum_{i=1}^h x_i^p+\sum_{j=1}^{\ell}y_j^p\right).
\]
\end{lem}

\Needspace{7\baselineskip}
\section{Variational estimates for general graphs}\label{sec 3}
We begin with estimates involving the minimum degree, the diameter and the number of edges.
\begin{thm}\label{thm 3-1}
Let $G=(V,E)$ be a finite connected simple undirected graph of~\mbox{order} $n\ge2$ and diameter $D$. For $0<p\le\infty$,
\[
 \frac{\delta(G)}{\delta(G)+1}
 \le \C_{G,p}\le
 \left(1-\frac1n\right)|E|^{1/p}D^{(1-1/p)_+}.
\]
Here $|E|$ is the number of edges. Let $\kappa(G)$ and $\lambda(G)$ denote the largest and smallest sizes of a nontrivial cut, respectively. For $0<p\le1$, the factor $|E|^{1/p}$ in the upper bound can be replaced by
\[
 \kappa(G)\left(\frac{|E|^{1-p}}{\lambda(G)}\right)^{1/p}.
\]
For $1<p\le\infty$, it can be replaced by $\kappa(G)^{1/p}$. The lower bound is sharp for each prescribed minimum degree when the order may vary.
\end{thm}
\begin{proof}
Choose $v$ of minimum degree. The ball $B_G(v,1)$ is a smallest nonsingleton ball. Thus for every $w\sim v$,
\[
 \M\delta_v(v)=1,\qquad \M\delta_v(w)=\frac1{\delta(G)+1}.
\]
Counting the edges at $v$ gives the lower bound. Equality holds on $K_{\delta(G)+1}$ by~\eqref{eq:complete-known}.

For $f\ge0$, the singletons and $V$ give $\max\M f=\max f$ and $\min\M f\ge m_f$. As in the centered case~\cite{LuZ},
\[
 \osc(\M f)\le\max f-m_f\le(1-1/n)\osc(f),\qquad
 \osc(f)\le D^{(1-1/p)_+}\Var_p(f).
\]
For the last estimate use subadditivity or H\"older's inequality along a shortest path joining the extreme values. This gives the first upper bound. For $0<p\le1$, concavity and Lemma~\ref{lem cuts} yield
\[
 \Var_p(\M f)^p\le |E|^{1-p}\kappa(G)^p(\osc(\M f))^p,\qquad
 \lambda(G)(\osc(f))^p\le\Var_p(f)^p.
\]
Here $\Var_1(\M f)\le\kappa(G)\osc(\M f)$, and the second estimate uses normalization. For $1<p<\infty$ the same lemma gives
\[
 \Var_p(\M f)^p\le \osc(\M f)^{p-1}\Var_1(\M f)
 \le\kappa(G)\osc(\M f)^p .
\]
For $p=\infty$ the oscillation bound suffices.
\end{proof}

We next derive bounds depending only on $n$ and $p$.
For this purpose we compare the averages on two consecutive balls with the same center.

\begin{lem}\label{lem layer}
Let $f\ge0$, $g=\M f$ and let $B=B_G(z,r)$ attain $g_x$ at $x\in B$.
Write $W=B_G(z,r+1)\setminus B$, $k=|B|$, $h=|W|>0$ and $N=k+h$. Let $\Delta_B$ be the average on $B$ minus that on $B\cup W$.
For $w\in W$ and $1\le p\le\infty$,
\begin{equation}\label{eq layer}
 g_x-g_w\le\Delta_B=\frac1{kN}\sum_{u\in W}\sum_{v\in B}(f_v-f_u)
 \le\frac hN\left(\frac{k+1}{2}\right)^{1-1/p}\Var_p(f).
\end{equation}
In particular,
\[
 \Var_\infty(g)\le\Phi_n\Var_\infty(f),\qquad
 \Phi_n=\frac{\lfloor(n+1)^2/4\rfloor}{2n}.
\]
\end{lem}
\begin{proof}
The first inequality follows by using $B\cup W$ at $w$.
List the values of $f$ on $B$ as $y_1\le\cdots\le y_k$ and, for $1\le i<k$ and $u\in W$, let
\[
 v_i=y_{i+1}-y_i,\qquad t_u=(y_1-f_u)_+.
\]
Assign each positive gap $v_i$ to an edge of $B$ crossing it, possible by connectedness.
Gaps assigned to one edge sum to at most its absolute difference. For each $u\in W$ choose an edge to $B$ to account for $t_u$. Hence for $1\le p<\infty$,
\[
 \sum_{i<k}v_i^p+\sum_{u\in W}t_u^p\le\Var_p(f)^p,
\]
and each entry is bounded by $\Var_\infty(f)$.
Expanding $y_j=y_1+\sum_{i<j}v_i$ gives
\[
 \frac Nh\Delta_B\le\sum_{i<k}\frac{k-i}k v_i+\frac1h\sum_{u\in W}t_u .
\]
All coefficients lie in $[0,1]$ and their sum is
\[
 \sum_{i=1}^{k-1}\frac{k-i}{k}+\frac{|W|}{h}
 =\frac{k-1}{2}+1=\frac{k+1}{2}.
\]
Thus H\"older gives~\eqref{eq layer}, including both endpoints.

If $x\sim w$ and $g_x>g_w$, every ball attaining $g_x$ omits $w$, so $w$ belongs to its next layer. Since $N\le n$, at $p=\infty$ we obtain
\[
 \frac{h(k+1)}{2N}
 \le\frac{(n-k)(k+1)}{2n}
 \le\frac{\lfloor(n+1)^2/4\rfloor}{2n}=\Phi_n .\qedhere
\]
\end{proof}

For $0<p\le1$ define
\[
 h_p=\frac{\Gamma((1+p)/2)\Gamma(1-p/2)}{2^{1+p}\sqrt{\pi}} .
\]
For any probability measure $\mu$ on $[0,1]$ the interval energy bound is
\begin{equation}\label{eq energy}
 \frac12\int_0^1\int_0^1|x-y|^p\,d\mu(x)\,d\mu(y)\le h_p .
\end{equation}
For $0<p<1$ the unique maximizing measure $\mu$ has density proportional to $[x(1-x)]^{-(1+p)/2}$~\cite{Bjorck,CL}. Varying $\mu$ towards a point mass at $x$ gives
\[
 \int_0^1 |x-y|^p\,d\mu(y)
 \le \int_0^1\!\int_0^1 |u-y|^p\,d\mu(y)\,d\mu(u).
\]
The right side is the mean of the left side. By continuity and full support, equality holds everywhere. Evaluating at zero and using the beta integral and the gamma duplication formula gives
\[
 \frac12\int_0^1 y^p\,d\mu(y)
 =\frac{\Gamma((1+p)/2)\Gamma(1-p)}{2\Gamma((1-p)/2)}=h_p .
\]
For $p=1$ the left side of~\eqref{eq energy} equals $\int_0^1 F(t)(1-F(t))\,dt$, with $F(t)=\mu([0,t])$. Its maximum is $h_1=1/4$, attained only by equal masses at the endpoints.

\begin{lem}\label{lem cut-neighborhood}
Let $\varnothing\ne S\subsetneq V$, $a=|\partial_E S|<\delta(G)$, $b=\delta(G)-a$ and $B_G(z,1)\subseteq S$.
Choose $u\in S$, $w\notin S$, $u\sim w$, with $|B_G(u,1)|=k$ as small as possible among the inner endpoints of $\partial_E S$. If $z\sim u$, then for $h=\M\delta_z$,
\[
 h_w=\max_{v\notin S}h_v=\frac1k,\qquad
 h_y\le\frac1{k+b}
\]
for at least $b$ neighbors $y$ of $w$ outside $S$ having no neighbor in $S$.
\end{lem}
\begin{proof}
At least $b$ neighbors of $w$ lie outside $S$ and have no neighbor in $S$. Each other neighbor accounts for a distinct cut edge. This count holds at every outer~endpoint.

Let $B$ contain $z$ and a vertex outside $S$. A shortest path from its center to a point on the opposite side crosses the cut. The inner endpoint of this crossing lies strictly inside $B$, since $z$ has no neighbor outside $S$. Hence $|B|\ge k$, with equality for $B_G(u,1)$ at $w$.

If $B$ contains $z$ and one of the indicated vertices $y$, both endpoints of the crossing lie strictly inside $B$. Besides the closed neighborhood of the inner endpoint, $B$ contains at least $b$ neighbors of the outer endpoint having no neighbor in $S$. The two sets are disjoint, so $|B|\ge k+b$.
\end{proof}

\begin{thm}\label{thm bounds}
Let $G\in\mathscr G_n$, $n\ge4$.

\begin{enumerate}[label=\textup{(\roman*)},leftmargin=*]
\item For $0<p\le1$,
\begin{equation}\label{eq smallbound}
 L_{n,p}\le\C_{G,p}\le
 \left[1+h_p(n-1)^2\left(1-\frac2n\right)^p\right]^{1/p},
\end{equation}
where
\[
 L_{n,p}=
 \begin{cases}
 \dfrac{\lceil\sqrt{n-1}\rceil}{1+\lceil\sqrt{n-1}\rceil},
      &0<p\le\tfrac12,\\[6pt]
 \tfrac23,&\tfrac12<p\le1,\quad n=4,5,\\[6pt]
 \tfrac34,&\tfrac12<p\le1,\quad n\ge6.
 \end{cases}
\]
The upper bound also holds with $h_p/\lambda(G)$ in place of $h_p$.
For $0<p\le1/2$ one has $\C_{G,p}>1$ unless every pair is covered. In particular, $\C_{G,p}>1$ if $D\ge3$.
\par\Needspace{14\baselineskip}
\item For $1<p<\infty$,
\begin{equation}\label{eq bigbound}
 L_{n,p}\le\C_{G,p}\le
 \left[1+\frac{n-2}{n}\left\lfloor\frac{(n-1)^2}4\right\rfloor\Phi_n^{p-1}\right]^{1/p},
\end{equation}
where
\[
 L_{n,p}=
 \begin{cases}
 \left[\dfrac{2^{-p}+(2/3)^p}{2}\right]^{1/p},&n=4,\\[6pt]
 \tfrac23,&n=5,\\[6pt]
 \left[(2/3)^p+\dfrac{12^{-p}}2\right]^{1/p},&n\ge6.
 \end{cases}
\]
\item For $p=\infty$,
\begin{equation}\label{eq bothinfty}
 \frac23\le\C_{G,\infty}\le\Phi_n .
\end{equation}
Both bounds are sharp for every $n\ge4$.
\end{enumerate}
\end{thm}

\begin{proof}
We first prove the upper bounds.
Take $f\ge0$ and set $g=\M f$. Orient edges so $g_x\ge g_y$. If $g_x=f_x$, then $g_x-g_y\le f_x-f_y$. These edges contribute at most $\Var_p(f)^p$ for finite~$p$.

Fix a maximum point $v$ of $f$. No remaining strict drop is incident with $v$ since $g_v=f_v=\max g$. Denote the remaining edges of strict drop by $F$.

For $0<p\le1$ subtract $\min f$, preserving all differences and $F$. Now $\max f=\osc(f)$. If $xy\in F$, a ball realizing $g_x$ has at least two vertices, whence $2g_x\le\sigma_f$. Thus
\[
 0<g_x-g_y\le g_x-m_f\le(1-2/n)g_x\le(1-2/n)\osc(f).
\]
Truncating $g$ off $v$ to $[m_f,m_f+(1-2/n)\osc(f)]$ preserves both endpoint values on each edge of $F$. Rescale the truncated values to $z_i\in[0,1]$. Applying~\eqref{eq energy} with mass $1/(n-1)$ at each $z_i$ gives
\[
 \sum_{e\in F}|dg(e)|^p
 \le (1-2/n)^p\osc(f)^p\sum_{i<j}|z_i-z_j|^p
 \le (1-2/n)^p\osc(f)^p h_p(n-1)^2 .
\]
Now use $\lambda(G)\osc(f)^p\le\Var_p(f)^p$ from Lemma~\ref{lem cuts}.

For $1<p<\infty$ assume $F\ne\varnothing$ and let $b=\max_{e\in F}|dg(e)|$. On $F$ the ball in~\eqref{eq layer} has $k\ge2$. Thus
\[
 b^p\le\frac hN\left(\frac{h(k+1)}{2N}\right)^{p-1}\Var_p(f)^p
 \le\frac{n-2}{n}\Phi_n^{p-1}\Var_p(f)^p,
\]
where the ball is chosen for an edge attaining $b$. Since $F$ avoids $v$, any cut meets at most $\lfloor(n-1)^2/4\rfloor$ edges of $F$. Lemma~\ref{lem cuts} gives
\[
 \sum_{e\in F}|dg(e)|^p\le b^{p-1}\sum_{e\in F}|dg(e)|
 \le \left\lfloor\frac{(n-1)^2}4\right\rfloor b^p .
\]
Adding the edges with $g_x=f_x$ proves both upper bounds. Lemma~\ref{lem layer} gives the~endpoint.

\smallskip
We turn to the lower bounds for $0<p\le1$. If there are no leaves, Theorem~\ref{thm 3-1} gives $2/3$. For a leaf $v$ with neighbor $u$, let $g=\M\delta_v$. For $x\notin\{v,u\}$,
\[
 g_v=1,\qquad g_u=\frac12,\qquad g_x\le\frac13.
\]
If $\deg(u)\ge3$, the edges at $u$ give $\Var_p(g)\ge\Var_1(g)\ge1/2+2/6$. If $\deg(u)=2$, some vertex has distance three from $v$ since $n\ge4$. Any ball through both vertices has size at least four, so the drop along a shortest path is at least $3/4$.

For $n\ge6$ it remains to obtain $3/4$ when $\delta(G)=2$. Choose $v$ of degree two and let $S$ be the union of the three-point balls through $v$. Their centers are $v$ or its degree-two neighbors. Thus $|S|\le5$. Let $g=\M\delta_v$. For $x\in S\setminus\{v\}$ and $y\notin S$,
\[
 g_v=1,\qquad g_x=\frac13,\qquad g_y\le\frac14.
\]
The two edges at $v$ each give a drop of $2/3$. We show that the other edges contribute a total absolute difference of at least $1/6$. If $|\partial_E S|\ge2$, two cut edges already give $2(1/3-1/4)=1/6$.

Suppose instead that the only crossing edge is $uw$, with $u\in S$. Each side of this bridge has at least three vertices. Choose $z$ farthest from $w$ outside $S$. Every ball $B$ containing $v,z$ satisfies
\[
 |B\cap S|\ge3,\qquad |B\setminus S|\ge3.
\]
Indeed, $B$ contains a path from $v$ to $u$. If $v\sim u$, then $\deg(u)\ge3$, since otherwise $w\in S$. Also $u$ lies strictly inside $B$, so $B_G(u,1)\subseteq B$ and only $w$ in this neighborhood lies outside $S$.

If the center lies in $S$, the choice of $z$ forces $B$ to contain the entire other side. Otherwise the radius is at least the distance from the center to $w$ plus two, which suffices to reach three vertices on that side.

Thus $g_z\le1/6$. A path from $u$ to $z$ avoiding $v$ contributes at least $g_u-g_z\ge1/6$. In either case
\[
 \frac{\Var_p(g)^p}{\Var_p(\delta_v)^p}
 \ge (2/3)^p+\tfrac12(1/6)^p
 \ge (3/4)^p .
\]
The first estimate uses subadditivity off $v$. For the second, concavity and $p4^{p-1}\le1$ give
\[
 (3/4)^p-(2/3)^p\le \frac p{12}(2/3)^{p-1}\le\tfrac12(1/6)^p .
\]

\Needspace{6\baselineskip}
We now sharpen the lower bound for $0<p\le1/2$. Suppose $\C_{G,p}\le1$. We first prove that every pair containing a minimum-degree vertex is covered. Write
\[
 m=\delta(G)+1,\qquad
 U_v=\bigcup_{\substack{B\in\mathcal B(G),\, |B|=m\\v\in B}} B .
\]
If $\deg(v)=\delta(G)$, then
\begin{equation}\label{eq union}
 |U_v|\le 1+\delta(G)^2 .
\end{equation}
Indeed the ball centered at $v$ already contains its $\delta(G)$ neighbors. Each neighbor of minimum degree adds at most $\delta(G)-1$ vertices.

For any such $v$, the $\delta(G)$ edges at $v$ have drop $1-1/m$ for $g=\M\delta_v$. Since $d^{1/2}\le d^p$ for $0\le d\le1$, our assumption implies
\begin{equation}\label{eq rest}
 \begin{aligned}
 \sum_{e\in E(G[V\setminus\{v\}])}|dg(e)|^{1/2}
 &\le \delta(G)\big[1-(1-1/m)^p\big]\\
 &\le \delta(G)\big(1-\sqrt{\delta(G)/m}\big)\\
 &<\tfrac12\sqrt{\delta(G)/m}.
 \end{aligned}
\end{equation}
For the last step we used
\[
 \delta(G)\big(1-\sqrt{\delta(G)/m}\big)
 =\frac{\delta(G)/m}{1+\sqrt{\delta(G)/m}}<\tfrac12\sqrt{\delta(G)/m}.
\]

Choose $v$ of minimum degree minimizing $|U_v|$. Suppose $S=U_v\ne V$, and let $R=V\setminus S$ and $a=|\partial_E S|$. Since $g=1/m$ on $S\setminus\{v\}$ and $g\le1/(m+1)$ on $R$, \eqref{eq rest} gives
\[
 \frac{a}{\sqrt{m(m+1)}}<\frac12\sqrt{\frac{\delta(G)}m},
 \qquad a<\frac{\sqrt{\delta(G)(m+1)}}2<\frac{\delta(G)+1}2 .
\]
As $a$ is an integer, $a\le\delta(G)/2$.
In particular $\delta(G)\ge2$. If $\delta(G)=2$, the cut is a single edge. The bridge argument above gives a path avoiding $v$ with total drop at least $1/6$, so the left side of~\eqref{eq rest} is at least $1/\sqrt6$, a contradiction.

Let $\delta(G)\ge3$. Choose $uw\in\partial_E S$, $u\in S$, minimizing $k=|B_G(u,1)|$. 

An $m$-point ball through $v,u$ has center $z$ of minimum degree with $B_G(z,1)\subseteq S$. Thus $z\ne u$ since $w\notin S$, and $z\sim u$. Set $b=\delta(G)-a$.

Lemma~\ref{lem cut-neighborhood} applied to $h=\M\delta_z$ gives
\[
 h_w=\max_{R}h=\frac1k,\qquad h_y\le\frac1{k+b}
\]
at $b$ neighbors $y$ of $w$ in $R$ with no neighbor in $S$.

If $k>m$, every minimum-degree neighbor of $z$ is in $S$ and has no neighbor outside $S$. Hence $U_z\subseteq S$. Minimality gives $U_z=S$, and $h=1/m$ on $S\setminus\{z\}$. Applying~\eqref{eq rest} at $z$ to the cut and the $b$ edges at $w$ now gives
\[
 a\sqrt{1/m-1/k}+b\sqrt{1/k-1/(k+b)}
 <\tfrac12\sqrt{\delta(G)/m}.
\]
For $k=m$ the same inequality holds because its first term vanishes.

Multiply the left side by $\sqrt m$. Using $\sqrt{1-m/k}\ge1-m/k$ and $k\ge m$, we obtain
\[
 \frac{\sqrt{\delta(G)}}2>
 a\left(1-\frac mk\right)+\frac mk\sqrt{\frac{b^3}{m+b}} .
\]
Since $b\ge\delta(G)/2$ and $b\ge2$, we have $m+b\le3b+1\le2b^2$.
The last square root is at least $\sqrt{b/2}\ge\sqrt{\delta(G)}/2$.
The convex combination can be smaller only if
\[
 k>m,\qquad 1\le a<\sqrt{\delta(G)}/2.
\]
Thus $\delta(G)\ge5$ and $a\le\delta(G)/4$.

Finally test $\mathbf 1_S$ and let $N=|S|$. Since $S=U_z$ and $u\sim z$, the ball $B_G(z,2)$ contains $S$ and $w$. Its vertices in $R$ are outer cut endpoints, so there are at most $a$ of them.

For each of the $b$ neighbors $y$ chosen above, any ball through $y$ meeting $S$ contains the closed neighborhood of an outer cut endpoint. At least $m-a$ vertices of this neighborhood lie in $R$. Thus
\[
 \M\mathbf 1_S(w)\ge\frac{N}{N+a},\qquad
 \M\mathbf 1_S(y)\le\frac{N}{N+m-a}.
\]
Subtracting gives a drop of at least
\[
 \frac{N}{N+a}-\frac{N}{N+m-a}
 =\frac{m-2a}{N+m+a(m-a)/N}\ge\frac1{2\delta(G)}.
\]
Indeed $m\le N\le1+\delta(G)^2$ by~\eqref{eq union}. The denominator is at most $1+\delta(G)^2+m+a\le\delta(G)(\delta(G)+2)$ and $m-2a\ge(\delta(G)+2)/2$. Thus
\[
 \Var_p(\M\mathbf 1_S)^p\ge\frac{b}{\sqrt{2\delta(G)}}
 \ge\frac{3\sqrt{\delta(G)}}{4\sqrt2}>a=\Var_p(\mathbf 1_S)^p,
\]
contrary to our assumption.

\smallskip
Thus $U_v=V$ at every minimum-degree vertex. If an uncovered pair remains, choose $v$ of least degree $k$ among all endpoints of such pairs. Then $k\ge m$ and $U_v$ contains every minimum-degree vertex.

Each of the $r=n-|U_v|$ other vertices has degree at least $k$. Each lies in a smallest ball and hence has a minimum-degree neighbor in $U_v\setminus\{v\}$. At most $r-1$ of its neighbors lie outside $U_v$, so
\[
 |E(V\setminus U_v,U_v\setminus\{v\})|\ge r\max\{1,k-r\}\ge k-1.
\]
Here $r(k-r)\ge k-1$ for $1\le r\le k-1$, while $r\ge k$ suffices by itself. On each of these edges $g=\M\delta_v$ drops by at least $1/[m(m+1)]$. Including the $k$ edges at $v$ gives
\[
 \frac{\Var_p(g)^p}{k}
 \ge\sqrt{1-1/m}+\frac{1-1/k}{\sqrt{m(m+1)}}>1.
\]
Indeed $k\ge m\ge3$ by~\eqref{eq union} and $n\ge4$, so
\[
 m\left(1-\sqrt{1-1/m}\right)
 \le\frac1{1+\sqrt{2/3}}<\frac23\sqrt{\frac34}
 \le (1-1/k)\sqrt{\frac{m}{m+1}} .
\]
This contradiction proves pair coverage. Hence $D\le2$ and $n\le1+\delta(G)^2$ by~\eqref{eq union}. Theorem~\ref{thm 3-1} now gives the claimed lower bound.

\smallskip
We next prove the lower bounds for $1<p<\infty$. At a nonleaf with no leaf neighbor every nonsingleton ball has at least three vertices. Testing a point mass there gives $2/3$.

If no leaf has a neighbor of degree at least three, we can use a vertex of maximum degree when that degree is at least three. Otherwise $G$ is a cycle or a path. Any vertex of a cycle or a middle vertex of a path of order at least five works. On $P_4$ we use
\[
 f=(0,1,0,0),\qquad \M f=(1/2,1,1/3,1/3).
\]
This gives the required bounds for $P_4$.

To compare the remaining tests, for $1\le p<\infty$ let
\[
 \rho(p)=\frac23(1+8^{-p}/2)^{1/p}.
\]
For $p>1$ this equals $L_{n,p}$ when $n\ge6$ and exceeds $L_{n,p}$ when $n=4,5$. It decreases from $\rho(1)=17/24$ to $2/3$.

Suppose a leaf $v$ has a neighbor $u$ of degree $r\ge3$. Take $f_v=a$, $f_u=1$ and $f=0$ elsewhere, with $a=2$ or $3$. Let $g=\M f$. For each $w\sim u$ with $w\ne v$,
\[
 g_v=a,\qquad g_u=\frac{a+1}{2},\qquad
 g_w\le\frac{a+1}4.
\]
Indeed a ball through $v,w$ contains $B_G(u,1)$, while one omitting $v$ gives at most $1/2$ at $w$. Counting the $r$ edges at $u$ gives
\begin{align*}
 a=3:\qquad &\C_{G,p}^p\ge\frac r{2^p+r-1}\ge\frac3{2^p+2},\\
 a=2:\qquad &\C_{G,p}^p\ge\frac{2^{-p}+(r-1)(3/4)^p}r\ge\frac{2^{-p}+2(3/4)^p}3 .
\end{align*}
For $1\le p\le2$, $(2^p+2)\rho(p)^p$ is a sum of positive multiples of exponentials, hence convex, and is below three at both endpoints.
For $2\le p<\infty$ the power mean in the second bound is at least $\sqrt{11/24}>\rho(2)$.

It remains to consider $n\ge6$ when every leaf has a neighbor of degree two. If $\delta(G)\ge3$, then $3/4>\rho(1)$ suffices.

Suppose a degree-two vertex $v$ has no leaf neighbor. The three-point balls through $v$ cover at most five vertices. Each is $B_G(v,1)$ or $B_G(u,1)$ for a degree-two neighbor $u$. A ball of radius two centered at a leaf adjacent to $u$ gives the same set.

The two drops at $v$ are $2/3$ and an edge leaving the union gives a further drop of at least $1/12$. Hence
\[
 \frac{\Var_p(\M\delta_v)^p}{\Var_p(\delta_v)^p}
 \ge \frac{2(2/3)^p+(1/12)^p}{2}=\rho(p)^p .
\]

We are left with graphs in which every degree-two vertex has a leaf neighbor and every leaf has a degree-two neighbor. Take a path $v,u,z$ starting at a leaf.
Then $\deg(z)\ge3$, since otherwise the component would have at most four vertices.
Each neighbor of $z$ either has degree at least three or lies between $z$ and a leaf.

For $1<p\le3/2$ take $f_v=2$, $f_u=1$ and zero elsewhere. For each $w\sim z$ with $w\ne u$,
\[
 g_v=2,\qquad g_u=3/2,\qquad g_z=1,\qquad
 g_w\le3/5.
\]
Indeed a ball through $v,w$ contains $B_G(z,1)\cup\{v\}$, and one omitting $v$ gives at most $1/2$ at $w$.
Two drops equal $1/2$ and at least two others are at least $2/5$. Thus
\[
 \C_{G,p}\ge[2^{-p}+(2/5)^p]^{1/p}
 \ge2^{2/3}\frac9{20}>\frac{17}{24}=\rho(1) .
\]

For $p\ge3/2$ let $f_z=8$, give value one to the degree-two neighbors of $z$ and zero elsewhere. Write $g=\M f$.

If $w\sim z$ has degree two, the three-point ball at $w$ contains $z,w$ and a leaf. All three-point balls through $z$ have this form, and larger balls have average at most $1+7/4$. Thus $g_w=3$. The drop $g_z-g_w=5$ accounts for the two original differences $7,1$ on this branch.

If $\deg(w)\ge3$, any ball through $z,w$ has size $\ell\ge4$. Since $f_w=0$,
\[
 g_w\le\frac52,\qquad
 g_z-g_w\ge\frac{11}2,\qquad |f_z-f_w|=8,
\]
where the first bound follows from $(8+\ell-2)/\ell\le5/2$ for balls containing $z$ and from $f\le1$ elsewhere.

These groups account for all nonzero differences of $f$. Since $8^p>7^p>16$,
\[
 \rho(p)\le\frac23\left(1+\frac1{48}\right)<\frac{24}{35}
 \le\min\left\{\frac{5}{(7^p+1)^{1/p}},\frac{11}{16}\right\}.
\]
Here $(1+7^{-p})^{1/p}\le1+1/24$ by concavity. Summing over the groups proves~\eqref{eq bigbound}.

On a fixed graph, $\Var_\infty(h)\le\Var_p(h)\le |E|^{1/p}\Var_\infty(h)$ for every $h$, whence
\[
 |E|^{-1/p}\C_{G,\infty}\le\C_{G,p}\le |E|^{1/p}\C_{G,\infty}.
\]
Letting $p\to\infty$ in the lower bound in~\eqref{eq bigbound} gives $2/3$ in all three cases. This is attained on $P_n$ by Theorem~\ref{thm 7-2}.

For the upper endpoint let $k=\lfloor(n-1)/2\rfloor$. Join $x_1$ of a path $x_1,\ldots,x_k$ to every vertex of a disjoint clique $W$ of order $n-k$.
Let $f(x_i)=i$, $f|_W=0$ and $g=\M f$. Then $\Var_\infty(f)=1$.
The path is a ball centered at $x_k$, so $g_{x_1}\ge(k+1)/2$.

Every ball meeting both $W$ and the path contains all of $W$ and an initial segment of the path. Extending this segment increases the average, so $g_w=m_f$ for $w\in W$. Hence
\[
 g_{x_1}-g_w\ge\frac{k+1}{2}-\frac{k(k+1)}{2n}
 =\frac{(n-k)(k+1)}{2n}=\Phi_n .\qedhere
\]
\end{proof}

We turn to the graphs minimizing $\C_{G,p}$ for small $p$.
For the set $A$ in Lemma~\ref{lem 2-2} write
\[
 a=|\partial_E A|,\qquad b=|E(X,Y)|,\qquad w=m-t,\qquad r=n-m .
\]
The variation of $\mathbf 1_A$ comes from $a$ edges. Its maximal function has a drop of at least $w/m$ on each of these edges and a further drop of at least $t/m-t/(m+1)$ on each of $b$ other edges. Hence for $0<p<\infty$,
\begin{equation}\label{eq cutgain}
 \C_{G,p}^p\ge(w/m)^p+\frac ba\left(\frac{t}{m(m+1)}\right)^p.
\end{equation}
\Needspace{6\baselineskip}
The next count compares the two contributions.

\begin{lem}\label{lem matching necessary}
Let $G\in\mathscr G_n$, $n\ge4$. If $m=\delta(G)+1\le n-2$ and $t\ge2$ in Lemma~\ref{lem 2-2},~then
\begin{equation}\label{eq cutcost}
 t\le2w+1,\qquad \frac a{nb}\log\frac mw\le\frac52 .
\end{equation}
In particular, if $0<p\le1/(3n)$ and $\C_{G,p}\le1$, then $\delta(G)\ge n-2$.
\end{lem}
\begin{proof}
Every $t$-set is covered. Counting these sets in the at most $n$ balls of size $m$ gives
\begin{equation}\label{eq cover}
 \frac{\binom nt}{n\binom mt}
 =\frac1{w+r}\prod_{j=1}^{r-1}\left(1+\frac t{w+j}\right)\le1 .
\end{equation}
For an uncovered $(t+1)$-set choose a ball of size $m$ covering each of its $t$-subsets.
Each ball misses the remaining vertex, so the centers are distinct. Each center misses $r-1$ vertices outside the set. Each outside vertex has at most $r$ nonneighbors. Thus
\[
 (t+1)(r-1)\le r(w+r-1),\qquad t\le w+\frac w{r-1}+r-1.
\]
For $1\le r-1\le w$ the right side is at most $2w+1$.
For $r\ge w+2$ the ratio in~\eqref{eq cover} increases with $r$ (successive ratio $(w+r+t)/(w+r+1)$).
If $t\ge2w+1$, its value at $r=w+2$ exceeds $2^{w+1}/(2w+2)\ge1$.
Thus $t\le2w+1$, with equality only if $r\le w+1$.

To prove the logarithmic estimate, suppose first that $b\ge w$.
For $t\le2w$, the bound $a\le tn$ gives $a\log(m/w)/(nb)\le2\log3$.
For $t=2w+1$ we have $n=t+w+r\le4w+2\le6w$.
Now $a\le n^2/4$ gives at most $(3/2)\log4$. Both bounds are below $5/2$.

Now suppose $b<w$.
Every $y\in Y$ misses a vertex of $A$ or has degree at least $m$, since otherwise $B_G(y,1)$ covers $A\cup\{y\}$. In either case $y$ has at least $w+1-|Y|$ neighbors in $X$. Thus
\[
 b\ge |Y|(w+1-|Y|),\qquad |Y|\ge w+1,\qquad r\ge w+1.
\]
Indeed the product is at least $w$ for $1\le|Y|\le w$, and $|X|\ge w$.

We claim that $t\le3$. Suppose $t\ge4$. Since $b<w\le\min\{|X|,|Y|\}$, choose $x\in X$ and $y\in Y$ incident with no edge of $E(X,Y)$. A ball of size $m$ through both must have center in $A$.

Consider the complements of these balls. No $t-2$ vertices can meet all the complements, since together with $x,y$ they would form an uncovered $t$-set.
Also $t-1$ complements cannot be disjoint, since each avoids $x,y$ and
\[
 (t-1)r-(n-2)=(t-2)(r-1)-w>0.
\]
There must therefore be $t$ complements. With fewer, one could meet each separately, using a common vertex for two if there were $t-1$.

It follows that every center in $A$ works for every such pair $x,y$.
The union of the complements thus lies in $A$ and the endpoints of the $b$ edges.
Choose a point common to two complements. The other $t-2$ must avoid it and be pairwise disjoint, or again $t-2$ points would suffice. Hence
\[
 t+2b\ge1+(t-2)r\ge1+(t-2)(w+1)>t+2b ,
\]
a contradiction. 

If $t\le w$, we now obtain $a\log(m/w)/(nb)\le3\log2$.
Otherwise $t=3$, $w=2$ and~\eqref{eq cover} gives $n\le9$, so the bound is $(9/4)\log(5/2)<5/2$.

If $\C_{G,p}\le1$ and $p\le1/(3n)$, Theorem~\ref{thm bounds}\textup{(i)} ensures $t\ge2$ whenever $m\le n-2$.
Since $m(m+1)/t<(n-1)^2/2<e^{n/2}$ (maximize $(n-1)^2e^{-n/2}$ at $n=5$),
\[
 \frac ab[1-(w/m)^p]\le\frac ab\,p\log\frac mw
 \le\frac56<e^{-1/6}<\left(\frac{t}{m(m+1)}\right)^p,
\]
contrary to~\eqref{eq cutgain}.
\end{proof}

\Needspace{11\baselineskip}
\begin{thm}\label{thm small}
Let $G\in\mathscr G_n$ with $n\ge4$.
\begin{enumerate}[label=\textup{(\roman*)},leftmargin=*,itemsep=5pt]
\item If $n$ is odd and $0<pn\log n\le1/2$, then
\[
 \C_{G,p}\ge\frac{n-1}{n},
\]
with equality if and only if $G\cong K_n$.
\item If $n$ is even and $0<pn\log n\le2/3$, then
\[
 \C_{G,p}\ge\frac{n-2}{n-1},
\]
with equality if and only if $G\cong J_n$.
\end{enumerate}
\end{thm}
\begin{proof}
Both lower bounds are strictly less than one, so we may assume $\C_{G,p}\le1$.
Let $m=\delta(G)+1$. For odd $n\ge5$ or even $n\ge8$, the hypotheses give $p\le1/(3n)$. Thus $m\ge n-1$ by Lemma~\ref{lem matching necessary}.

For $n=4,6$, every pair is covered by Theorem~\ref{thm bounds}\textup{(i)}.
By~\eqref{eq union}, $m\ge3$ for $n=4$ and $m\ge4$ for $n=6$.
We need only exclude $n=6$, $m=4$. In this case $a\le9$, $t\ge2$, $w\ge1$ and $p\le1/(9\log 6)$. Hence~\eqref{eq cutgain} yields
\[
 \C_{G,p}^p\ge4^{-p}+\frac{10^{-p}}9
 \ge1+\frac{1-p\log(4^9\cdot10)}9>1,
\]
since $4^9\cdot10<6^9$. Consequently $m\ge n-1$ in all cases.

Thus each vertex has at most one nonneighbor, so the missing edges form a matching. Suppose this matching is nonempty and leaves $h\ge1$ vertices unmatched.
The balls of size $n-1$ are precisely the complements of single matched vertices. Hence a set is uncovered exactly when it contains every matched vertex. In particular, a single missing edge would contradict pair coverage.

Take $A$ to be all matched vertices except one. This gives the sets of Lemma~\ref{lem 2-2}.
The omitted vertex forms $Y$ and the $h$ unmatched vertices form $X$. Thus
\[
 m=n-1,\quad t=n-h-1,\quad w=b=h,\quad a\le(n-h-1)(h+1).
\]
If $n$ is odd, then $h\ge1$, while if $n$ is even, then $h\ge2$ by parity.
In either case the hypothesis gives $pn\log n\le h/(h+1)$. Consequently,
\begin{align*}
 \frac ab\big[1-(w/m)^p\big]
 &\le \frac{(n-h-1)(h+1)}h\,p\log\frac{n-1}h\\
 &\le 1-\frac{h+1}n < [n(n-1)]^{-p}
 \le \left(\frac{t}{m(m+1)}\right)^p .
\end{align*}
Here $[n(n-1)]^{-p}>\exp(-2/n)>1-2/n$. This contradicts~\eqref{eq cutgain}.

For odd $n$ only $K_n$ remains. For even $n$ the possibilities are $K_n$ and $J_n$.
By~\eqref{eq:complete-known}, $\C_{K_n,p}=(n-1)/n$.
For even $n$, Theorem~\ref{thm 5-1}, proved independently below, gives
\[
 \C_{J_n,p}=\frac{n-2}{n-1}<\frac{n-1}{n}.
\]
This proves both assertions.
\end{proof}

\Needspace{9\baselineskip}
\begin{rem}\label{rem 3-1}
At order four $J_4$ is the unique minimizer for all $0<p\le1$. Indeed, a leaf gives at least $3/4$ by the proof of Theorem~\ref{thm bounds}. Apart from $K_4$ and $J_4$, the only leafless graph misses one edge. Testing a point mass at its endpoint gives two drops of $2/3$ and two of $1/12$.

Let $n\ge5$ and $m_n=\lfloor n^2/4\rfloor$. Suppose $G$ is neither $K_n$ nor, at even order, $J_n$. Count the cut edges in Lemma~\ref{lem 2-2} and one edge between $X$ and $Y$. The latter gives a drop of at least $t/[m(m+1)]\ge1/[n(n-1)]$. Hence
\[
 \frac{\Var_p(\M\mathbf 1_A)}{\Var_p(\mathbf 1_A)}
 >\frac{1}{n-1}\left(1+\frac{n^{-p}}{m_n}\right)^{1/p}.
\]
Indeed, if the cut has $m_n$ edges then at least one cut drop exceeds $1/(n-1)$. Otherwise the contribution of the additional edge is divided by fewer than $m_n$ edges.

The displayed lower bound decreases strictly from infinity to a value below $(n-2)/(n-1)$ at $p=1$. Let $s_n=(n-1)/n$ for odd $n$ and $s_n=(n-2)/(n-1)$ for even $n$. This test proves uniqueness for $0<p\le\tau_n$, where $\tau_n$ is the unique root of
\[
 \tau_n\log((n-1)s_n)=\log(1+n^{-\tau_n}/m_n)\le1/m_n .
\]
Hence $\tau_n\log n\to0$ and $\tau_n\sim4/(n^2\log n)$.

For $n\ge3$, the families of balls on $K_n$ and, at even order, $J_n$ are invariant under exchanging two vertices $x,y$. If a ball realizing the larger maximal value omits the other vertex, this exchange changes its average by at most $|f_x-f_y|$. Thus for every $x\sim y$,
\[
 |\M f(x)-\M f(y)|\le|f_x-f_y|.
\]
On every other graph Lemma~\ref{lem 2-2} gives $\C_{G,p}\to\infty$ as $p\downarrow0$, since the test increases the number of nonzero edge differences.
\end{rem}

The preceding bounds identify the minimizing graphs for small exponents. We next consider the minimum over the full range $0<p\le1$.

\Needspace{7\baselineskip}
\begin{thm}\label{thm min-asym}
Uniformly in $0<p\le1$,
\[
 \lim_{n\to\infty}\min_{G\in\mathscr G_n}\C_{G,p}=1.
\]
\end{thm}
\begin{proof}
By~\eqref{eq:complete-known}, the minimum is at most $(n-1)/n$. If the assertion fails, there exist $0<\varepsilon<1$ and a sequence of graphs $G$ of orders $n\to\infty$ with exponents $0<p\le1$, possibly depending on $n$, such that $\C_{G,p}\le1-\varepsilon$. Theorem~\ref{thm 3-1} gives
\[
 1-\frac{1}{\delta(G)+1}\le1-\varepsilon,
 \qquad \delta(G)+1\le\frac1\varepsilon.
\]

A singleton of minimum degree therefore has bounded cut size. Let $a$ be the smallest integer for which, along some subsequence, there are nonempty sets $A$ of uniformly bounded size with $|\partial_E A|=a$. Pass to this subsequence. Since $G$ is connected and $n\to\infty$, we have $a\ge1$.

Let $g=\M\mathbf 1_A$ and fix $0<t<\varepsilon$. We claim that $\{g>t\}$ has uniformly bounded size. Indeed, each of its vertices belongs to a ball $B$ satisfying
\[
 t<\frac{|A\cap B|}{|B|},\qquad |B|<\frac{|A|}{t}.
\]
There are only boundedly many such balls. To see this, follow a shortest path from a vertex of $A\cap B$ to the center of $B$. The first step has at most $|A|-1+a$ choices. Each subsequent step starts strictly inside $B$, so all its possible next vertices belong to $B$. Both the path length and the radius are bounded by $|B|$, since $B\ne V$ for large $n$. This proves the claim.

For $t\le u<1$ we have $A\subseteq\{g>u\}\subseteq\{g>t\}$. Thus for all sufficiently large $n$ every such level set has at least $a$ cut edges. Otherwise a further subsequence with a fixed smaller cut size would contradict the choice of $a$.

Let $h=(g-t)_+/(1-t)$. Since $0\le g\le1$, we have $0\le h\le1$ and $(1-t)|dh(e)|\le |dg(e)|$ on every edge. For $0<p\le1$, the level-set formula used in Lemma~\ref{lem cuts} gives
\begin{align*}
 \Var_p(g)^p
 &\ge (1-t)^p\Var_p(h)^p
 \ge (1-t)^p\Var_1(h)\\
 &=(1-t)^p\int_0^1|\partial_E\{g>t+(1-t)s\}|\,ds\\
 &\ge (1-t)^p a
 >(1-\varepsilon)^p\Var_p(\mathbf 1_A)^p,
\end{align*}
where the last inequality follows from $\Var_p(\mathbf 1_A)^p=a$ and $t<\varepsilon$. This contradicts $\C_{G,p}\le1-\varepsilon$.
\end{proof}

\Needspace{11\baselineskip}
We now turn to the largest variation constant among graphs of a given order.

\begin{thm}\label{thm growth}
As $n\to\infty$, the following estimates hold.
\begin{enumerate}[label=\textup{(\roman*)},leftmargin=*,itemsep=5pt]
\item Uniformly in $0<p\le1$,
\[
 \max_{G\in\mathscr G_n}\C_{G,p}^p=(h_p+o(1))n^2.
\]
In particular, for each fixed $0<p\le1$, the maximum of $\C_{G,p}$ has order $n^{2/p}$.
\item Uniformly in $1<p\le\infty$,
\[
 \max_{G\in\mathscr G_n}\C_{G,p}\asymp n^{1+1/p}.
\]
\end{enumerate}
\end{thm}

\begin{proof}
The upper bounds follow from~\eqref{eq smallbound}--\eqref{eq bothinfty} since $\Phi_n\asymp n$.

For $0<p\le1$, fix distinct $z_1,\ldots,z_m\in(0,1)$ with weights $\omega_j>0$ summing to one. We construct a clique on which the maximal function is $z_j+o(1)$ at $(\omega_j+o(1))n$ vertices for each $j$.

Let $A$ be a clique of size $s=\lfloor n^{2/3}\rfloor$, with just one edge to a vertex $u$ outside $A$. 

Make a second clique, partitioned into nonempty sets $Q_i$. For each $Q_i$ add a distinct path $u,a_i,b_i,c_i$ and join $c_i$ to every vertex of $Q_i$. There are no other edges. If there are $r$ sets, the order is $s+1+3r+\sum_i|Q_i|$.

For $f=\mathbf 1_A$ we have $\Var_p(f)=1$. On $Q_i$ the ball $B_G(a_i,3)$ contains $A$, all of $Q_i$, and only $2r+2$ other vertices. 

Conversely any ball meeting both $A$ and $Q_i$ contains $Q_i$, since its vertices have the same closed neighborhood. Hence for each $x\in Q_i$,
\begin{equation}\label{eq cliques}
 \frac{s}{s+|Q_i|+2r+2}\le\M f(x)\le\frac{s}{s+|Q_i|}.
\end{equation}
For each $j$ let
\[
 q_j=\left\lfloor\frac{s(1-z_j)}{z_j}\right\rfloor,\qquad
 r_j=\left\lfloor\frac{\omega_j(n-s-1)}{q_j+3}\right\rfloor .
\]
Take $r_j$ sets of size $q_j$ for each $j$ and add the unused vertices to one set. As $n\to\infty$,
\[
 r=\sum_jr_j=O(n^{1/3})=o(s),\qquad r_jq_j=\omega_jn+o(n),
 \qquad \frac{s}{s+q_j}\longrightarrow z_j.
\]
The enlarged set has only $O(s)$ vertices. Off that set, \eqref{eq cliques} gives the required uniform approximation in each group.

For $p_n\to p_*\in[0,1]$, the edges between distinct groups give
\[
 \liminf_{n\to\infty}n^{-2}\max_{G\in\mathscr G_n}\C_{G,p_n}^{p_n}
 \ge\sum_{j<\ell}\omega_j\omega_\ell|z_j-z_\ell|^{p_*}.
\]
For $p_*>0$, approximate the maximizing measure in~\eqref{eq energy} by finite distributions in $(0,1)$. The kernel is continuous, so the right side approaches $h_{p_*}$. 

For $p_*=0$ take equal weights and let $m\to\infty$, giving $1/2=\lim_{p\downarrow0}h_p$. By compactness of $[0,1]$ this proves uniformity.

For $1<p\le\infty$ take a path $u,x_1,\ldots,x_k$, $k=\lfloor(n-1)/3\rfloor$. Add two disjoint sets $X,Y$ of orders $k$ and $b=n-1-2k$. Join $u$ to $X$ and every vertex of $X$ to every vertex of $Y$, with no further edges.

Set $f(x_i)=i$ and $f=0$ elsewhere. On $X$ we use the ball $B_G(x_k,k+1)$. Any ball meeting $Y$ and some $x_i$ contains $X\cup Y\cup\{u\}$ and an initial segment of the path. Indeed centers in $X$ and $Y$ require radii at least two and three, respectively, and for centers on the path this follows from the distances.

Extending the segment increases the average. Thus for $x\in X$ and $y\in Y$,
\[
 \M f(x)\ge\frac{\sigma_f}{n-b},\qquad \M f(y)=\frac{\sigma_f}{n},
 \qquad \M f(x)-\M f(y)\ge\frac{\sigma_f b}{n(n-b)} .
\]
As $\sigma_f=k(k+1)/2$ and $\Var_p(f)=k^{1/p}$, these $kb$ edges give, uniformly in $p$,
\[
 \C_{G,p}\ge\frac{(kb)^{1/p}}{k^{1/p}}\frac{k(k+1)b}{2n(n-b)}
 \asymp n^{1+1/p} .\qedhere
\]
\end{proof}

\section{Extremizers on complete graphs}\label{sec 4}
For $f\ge0$ on $K_n$, $\M f(i)=\max\{f_i,m_f\}$. We determine all cases of equality in~\eqref{eq:complete-known}.

\begin{thm}\label{thm 4-1}
Let $n\ge2$ and $0<p\le\infty$. A real function $f$ attains $\C_{K_n,p}=(n-1)/n$ if and only if there exist a vertex $v$ and $a,b\in\R$ with $ab\ge0$ and $|a|<|b|$ such that
\[
 f_v=b,\qquad f|_{V\setminus\{v\}}\equiv a.
\]
\end{thm}
\begin{proof}
The stated functions give equality, since each nonzero edge difference is multiplied in modulus by $(n-1)/n$. Conversely, arrange the values of a nonconstant nonnegative $f$ as $a_1\le\cdots\le a_n$. Write $g_i=\max\{a_i,m_f\}$ and let $r$ be the first index with $a_r\ge m_f$. Then $2\le r\le n$.

For $1\le p<\infty$, retain the coefficients in the ordered-average argument of~\cite{GRM1}. The mean of the first $i$ values is at most $m_f$. For $i\ge r$, convexity gives
\begin{align*}
 \sum_{j<i}(g_i-g_j)^p&\le(i-1)(a_i-m_f)^p\\
 &\le(i-1)\left(\frac1i\sum_{j<i}(a_i-a_j)\right)^p
 \le\left(\frac{i-1}{i}\right)^p\sum_{j<i}(a_i-a_j)^p .
\end{align*}
For $i<r$ the left side is zero. Every pair with $j<i<n$ thus has a coefficient strictly below $((n-1)/n)^p$. Equality forces $a_1=\cdots=a_{n-1}$.

For $0<p<1$ suppose $r<n$. Following~\cite{GKM,GRM1}, delete $a_r$. The new mean $(nm_f-a_r)/(n-1)$ is at most $m_f$, and lowering the threshold in $\max\{a_i,m_f\}$ cannot decrease a difference in modulus. By~\eqref{eq:complete-known} on $K_{n-1}$ the edges avoiding $r$ therefore satisfy the bound with the smaller factor $(n-2)/(n-1)$. They include a nonzero difference of $f$ between $1$ and $n$. On the edges through $r$ set $u=a_r-m_f$. For every $j<r$ we have $a_r-a_j\ge u$, and
\[
 \sum_{j<r}(a_r-a_j)=\sum_{i>r}(a_i-a_r)+nu.
\]
Therefore Lemma~\ref{lem 2-6} bounds the sum $\sum_{i>r}(a_i-a_r)^p+(r-1)u^p$ by $((n-1)/n)^p\sum_{i\ne r}|a_i-a_r|^p$. The total bound is strict.

For $0<p<1$ it remains to treat $r=n$. With $L=a_n-a_1$, every intermediate vertex satisfies $(a_n-a_i)^p+(a_i-a_1)^p\ge L^p$. Adding the edge from $1$ to $n$ gives $\Var_p(f)^p\ge(n-1)L^p$, whereas $\Var_p(g)^p=(n-1)(a_n-m_f)^p$. Hence
\[
 \frac{\Var_p(g)}{\Var_p(f)}\le\frac{a_n-m_f}{L}
 =\frac1n\sum_{i<n}\frac{a_n-a_i}{L}\le\frac{n-1}{n}.
\]
For $p=\infty$ the first inequality is an equality for every $r$, by oscillation. Equality in the last inequality requires all $a_i$ with $i<n$ to equal $a_1$.

For real functions use Lemma~\ref{lem 2-1}. At $p=\infty$ a nonzero value of sign opposite to the unique largest modulus would give an edge difference strictly greater than the oscillation of $|f|$. This also proves the stated sign condition at the endpoint.
\end{proof}

\section{Complete graphs minus a perfect matching}\label{sec 5}

Let $n\ge4$ be even and $G=J_n$. This is the Tur\'an graph $T_{n,n/2}$, also called the cocktail party graph. Each part consists of a pair of vertices. By Tur\'an's theorem~\cite[Theorem~1.2.4]{ZhaoTuran}, $J_n$ uniquely maximizes the number of edges, up to isomorphism, among the $K_{n/2+1}$-free graphs of order $n$.

Let $i^*$ be the partner of $i$ in the deleted matching. Besides singletons and $V$, the balls are exactly
\[
 B_G(i^*,1)=V\setminus\{i\},\qquad i\in V.
\]
Any two vertices lie in one of these balls, since we may omit a third vertex. Thus $\M\delta_v$ equals one at $v$ and $1/(n-1)$ elsewhere. For every $0<p\le\infty$ the resulting quotient is $(n-2)/(n-1)$.

By Lemma~\ref{lem 2-1} we may first take $f\ge0$ with minimum zero. Label the vertices so that $f_1=0$ and $f_2=\min_{j\ne1}f_j$. The vertices $1,2$ need not be partners. At every vertex except $1$, the largest nonsingleton average is $m_*=\sigma_f/(n-1)$, obtained by omitting $1$. At $1$ we compare the ball omitting $2$ with $V$. Hence for $g=\M f$,
\begin{equation}\label{eq match-ball}
 \begin{gathered}
 g_i=\max\{f_i,m_*\}\quad(i\ne1),\qquad g_1=m_*-\gamma,\\
 \gamma=\min\left\{\frac{f_2}{n-1},\,m_*-m_f\right\}.
 \end{gathered}
\end{equation}
Call $i$ high if $f_i>m_*$ and low otherwise. Both $1$ and $2$ are low since $m_*$ is the mean of $f_2,\ldots,f_n$.

For $0<p<1$ we first estimate the edges at a high vertex with a high neighbor. After each application of the next lemma we delete that vertex and its incident edges, keeping the original values of $f$ and $g$.

\begin{lem}\label{lem remove}
Let $0<p<1$ and choose a vertex $i$ of least value among the remaining high vertices. If $i$ has a remaining high neighbor and $F_i$ is the set of remaining edges at $i$, then
\[
 \sum_{e\in F_i}|dg(e)|^p\le
 \left(\frac{n-2}{n-1}\right)^p\sum_{e\in F_i}|df(e)|^p .
\]
\end{lem}
\begin{proof}
Let $u=f_i-m_*$, and let $v=u+\gamma$ if $i\sim1$ and $v=u$ otherwise.
The average on $B_G(i,1)$ is at most $m_*$, and at most $g_1$ if the ball contains $1$. Thus it is at most $f_i-v$. Removing vertices of value above $m_*$ preserves this upper bound.

Let $k$ and $r$ count the remaining high and low neighbors of $i$, respectively. We have $k\ge1$, and $r\ge1$ since at least one of $1,2$ is adjacent to $i$. Write $N=1+k+r\le n-1$. On the high neighbors let $x_j=f_j-f_i\ge0$ and $X=\sum x_j$. On the low neighbors let $y_j=f_i-f_j\ge u$. The average bound gives $\sum y_j\ge X+Nv$.

By concavity, $(u+s)^p+(u+t)^p\ge u^p+(u+s+t)^p$ for $s,t\ge0$. Concentrating the excess over $u$ in one term gives
\[
 \sum y_j^p\ge(r-1)u^p+[X+Nv-(r-1)u]^p
 \ge(r-1)u^p+[X+(k+2)v]^p .
\]
For $g$ the low neighbors contribute $(r-1)u^p+v^p$, and the high neighbors contribute $\sum x_j^p$ for both functions.
The $r-1$ copies of $v$ and the entry $X+(k+2)v$ sum to $X+Nv$. Lemma~\ref{lem 2-6} gives
\[
 \sum x_j^p+rv^p\le\left(1-\frac1N\right)^p
 \left(\sum x_j^p+(r-1)v^p+[X+(k+2)v]^p\right).
\]
Replacing $(r-1)v^p$ on both sides by $(r-1)u^p$ preserves the inequality since the factor is less than one. The preceding lower bound for $\sum y_j^p$ and $N\le n-1$ finish the proof.
\end{proof}

Repeat Lemma~\ref{lem remove} until the least remaining high vertex has no high neighbor. If there were any high vertices, the remaining set $\mathcal H$ consists of one vertex or two partners. We next compare the edges from $\mathcal H$ to a fixed low vertex other than $1$.

\begin{lem}\label{lem pay}
For $0<p<1$ and each low vertex $j\ne1$,
\begin{equation}\label{eq low-sum}
 \sum_{\substack{i\in\mathcal H\\i\sim j}}
 \left[\left(\frac{n-1}{n-2}\right)^p|g_i-g_j|^p-|f_i-f_j|^p\right]
 \le\frac{p(n-3)}{n-2}(f_j-f_2)^p .
\end{equation}
\end{lem}
\begin{proof}
Let $I$ be the set of indices with positive summand and suppose $k=|I|\ge1$. For $i\in I$ write
\[
 v_i=f_i-f_j,\qquad a_i=v_i-[\sigma_f-(n-1)f_j].
\]
Since $j$ is low, the bracket is nonnegative. By \eqref{eq match-ball},
\[
 \frac{n-1}{n-2}(g_i-g_j)=v_i+\frac{a_i}{n-2},
 \qquad 0<a_i\le v_i.
\]
Subtracting the bracket just once and using $f_w\ge f_2$ for $w\ne1$ gives
\begin{align*}
 0<\sum_{i\in I}a_i
 &\le (n-1-k)f_j-\sum_{w\notin I}f_w\\
 &\le(n-2-k)(f_j-f_2).
\end{align*}
In particular $1\le k\le n-3$. The tangent inequality for $s^p$ at $v_i$ now gives
\begin{align*}
 \sum_{i\in I}\left[\left(v_i+\frac{a_i}{n-2}\right)^p-v_i^p\right]
 &\le\frac p{n-2}\sum_{i\in I} a_i v_i^{p-1}
 \le\frac p{n-2}\sum_{i\in I}a_i^p\\
 &\le\frac p{n-2}k^{1-p}(n-2-k)^p(f_j-f_2)^p .
\end{align*}
Both $k$ and $n-2-k$ are at most $n-3$, proving \eqref{eq low-sum}.
\end{proof}

\Needspace{10\baselineskip}
\begin{thm}\label{thm 5-1}
Let $n\ge4$ be even. For $0<p\le\infty$,
\[
 \C_{J_n,p}=\frac{n-2}{n-1}.
\]
A nonconstant real function $f$ is an extremizer if and only if there exist a vertex $v$ and $a,b\in\R$ with $ab\ge0$ and $|a|<|b|$ satisfying the applicable condition below.
\begin{enumerate}[label=\textup{(\roman*)},leftmargin=*,itemsep=2pt]
\item For $0<p<\infty$, $f_v=b$ and $f_j=a$ for every $j\ne v$.
\item For $p=\infty$, $f_v=b$, $f_j=a$ for $j\sim v$, and
$|f_{v^*}|\le|a|$, $|f_{v^*}-a|\le|b-a|$.
\end{enumerate}
\end{thm}
\begin{proof}
For finite $p$ use the normalization in \eqref{eq match-ball}. The point mass test gives the lower bound, so we prove the upper bound and determine when equality holds.

Suppose $0<p<1$. If there is no high vertex, all $f_j$ with $j\ne1$ equal their mean $m_*$, and the quotient is $1/n$. Otherwise apply Lemma~\ref{lem remove} as above. For $i\in\mathcal H$ adjacent to $1$,
\[
 g_i-g_1\le f_i-\frac{\sigma_f-f_2}{n-1}
 \le \frac{n-2}{n-1}f_i .
\]
Equality requires $\sigma_f-f_2=f_i$, so all vertices except $1,2,i$ have value zero. There is at least one such vertex, whence $f_2=0$ as well.

For each low $j\ne1$ we compare the right side of \eqref{eq low-sum} with the decrease on one edge joining low vertices. If $j\sim1$, then $(n-1)\gamma\le f_2\le f_j$, so
\begin{align*}
 f_j^p-\left(\frac{n-1}{n-2}\gamma\right)^p
 &\ge[1-(n-2)^{-p}]f_j^p\\
 &\ge\frac{p(n-3)}{n-2}(f_j-f_2)^p .
\end{align*}
The last inequality is strict for $f_j>0$ by strict concavity at one.
If $j=1^*$ and $f_j>f_2$, use $\{j,2\}$ instead. Its difference is $f_j-f_2$ for $f$ and zero for $g$. If $j=1^*$ and $f_j=f_2$, the right side of \eqref{eq low-sum} vanishes.
These edges are distinct and all unused edges between low vertices have zero difference for $g$. Summation proves the bound.

If equality holds and some $i\in\mathcal H$ is adjacent to $1$, we have already seen that $f$ is supported at $i$. Otherwise $\mathcal H=\{1^*\}$. Vertex $2$ is adjacent to both $1$ and $1^*$, so equality on $\{1,2\}$ forces $f_2=0$. Now \eqref{eq low-sum} at $j=2$ must be an equality, giving
\[
 f_{1^*}-\frac{\sigma_f}{n-1}=\frac{n-2}{n-1}f_{1^*}.
\]
Thus $\sigma_f=f_{1^*}$ and again $f$ is a point mass up to scaling.

For $1\le p<\infty$ count each nonzero difference at its higher endpoint. If $g_i=f_i$, the ball $B_G(i,1)$ contains every $j\sim i$, so
\begin{equation}\label{eq Jdrop}
 (g_i-g_j)_+\le\frac1{n-1}\sum_{w\sim i}(f_i-f_w)_+ .
\end{equation}
Indeed $f_i-(\sigma_f-f_{i^*})/(n-1)=\sum_{w\sim i}(f_i-f_w)/(n-1)$.
If $g_i>f_i$, the only possible descent is to $1$, of size $\gamma\le f_i/(n-1)$ when $i\ne1$. Thus \eqref{eq Jdrop} holds in either case. Convexity yields
\[
 \sum_{j\sim i}(g_i-g_j)_+^p\le
 \left(\frac{n-2}{n-1}\right)^p\sum_{w\sim i}(f_i-f_w)_+^p .
\]
Summing over $i$ proves the bound.

At equality, each $i$ with a positive term on the right must have $g_i=f_i$ and a descent to every neighbor, since all $n-2$ terms on the left must attain the same positive bound in \eqref{eq Jdrop}. Equality in the ball comparison gives
\[
 g_j=\frac{\sigma_f-f_{i^*}}{n-1}\qquad(j\sim i).
\]
Taking $j\ne1$ gives $g_j\ge m_*$, hence $f_{i^*}=0$. Two such vertices cannot be adjacent, since each would have a descent to the other. They cannot be partners either, since both have positive values. There is at least one by connectedness, hence exactly one. Its removal leaves a connected graph on which $f$ is constant. Undoing the normalization and applying Lemma~\ref{lem 2-1} proves \textup{(i)} in both directions.

For $p=\infty$ let $L=\Var_\infty(f)$ for the original real function and apply \eqref{eq Jdrop} to $|f|$ after subtracting its minimum. This bounds every descent by $(n-2)L/(n-1)$. A descent from $i$ with $\M f(i)>|f_i|$ is at most $L/(n-1)$. Hence equality on an edge from $i$ to $j$ requires
\[
 |f_i|-|f_w|=L\quad(w\sim i),\qquad
 \M f(j)=\frac{\sigma_{|f|}-|f_{i^*}|}{n-1}.
\]
At $j$ we may omit a neighbor $w\ne j$ of $i$ instead of $i^*$. Comparing the two averages gives $|f_{i^*}|\le |f_w|$. Since $|f_i-f_w|\le L$, the neighbors have a common value $a$ with $af_i\ge0$. The edges at $i^*$ give $|f_{i^*}-a|\le L$.

Conversely, under \textup{(ii)}, $L=|b|-|a|$ and the largest average at any neighbor of $v$ is $(|b|+(n-2)|a|)/(n-1)$, obtained by omitting $v^*$. This gives the required descent.
\end{proof}

\section{Sharp constants and extremizers on star graphs}\label{sec 6}
Let $n\ge3$. Label the center of $S_n$ by $0$ and the leaves by $1,\ldots,n-1$.
As in the centered case~\cite{LuZ}, for $f\ge0$ write
\[
 x=f(0),\qquad \xi_i=f(i)-x,\qquad
 s=\frac1n\sum_{i=1}^{n-1}\xi_i=m_f-x .
\]
For $g=\M f$ let $\eta_i=|g(i)-g(0)|$. The only balls are singletons, center--leaf pairs and $V$. Hence
\begin{equation}\label{eq star}
 h=g(0)-x=\max\{0,\tfrac12\max_i\xi_i,s\},\qquad
 y_i=g(i)-x=\max\{\xi_i,\xi_i/2,s\}.
\end{equation}
Thus $\eta_i=|y_i-h|$. With $\boldsymbol\xi=(\xi_i)_{i=1}^{n-1}$ and $\boldsymbol\eta=(\eta_i)_{i=1}^{n-1}$ the ratio is $\|\boldsymbol\eta\|_p/\|\boldsymbol\xi\|_p$. Every nonzero $\boldsymbol\xi$ occurs, by choosing $x\ge\max\{0,-\min_i\xi_i\}$.

\begin{lem}\label{lem 6-1}
If $h=0$ or $h=s$, then $\eta_i\le|\xi_i|/2$ for all $i$. Otherwise, after relabeling and scaling, $\xi_1=\max_i\xi_i=1$, $h=1/2>s$. For $2\le i\le n-1$, let $r_i=|\xi_i|$. Then $\eta_1=1/2$ and for each such $i$,
\begin{equation}\label{eq flip}
 \eta_i\le\min\left\{\frac{1+r_i}{2},\frac{n-2}{2n}
              +\frac1n\sum_{j=2}^{n-1}r_j\right\}.
\end{equation}
All bounds in~\eqref{eq flip} are attained simultaneously by taking $\xi_i=-r_i$ for $i\ge2$.
\end{lem}
\begin{proof}
When $h=0$, $\xi_i/2\le y_i\le0$. When $h=s$, we have $s\ge\max\{0,\xi_i/2\}$, so $\eta_i=(\xi_i-s)_+\le|\xi_i|/2$. In the remaining case write $s'=(1-\sum_{j\ge2}r_j)/n\le s$. If $y_i<1/2$, then $y_i\ge\max\{-r_i/2,s'\}$, so
\[
 \eta_i=\tfrac12-y_i\le\min\{(1+r_i)/2,1/2-s'\}.
\]
If $y_i\ge1/2$, then $y_i=\xi_i=r_i\le1$, so
\[
 \eta_i=r_i-\tfrac12\le r_i/2,\qquad
 \tfrac12-s'-r_i/2
 =\frac{n-2}{2n}(1-r_i)+\frac1n\sum_{\substack{j\ge2\\j\ne i}}r_j\ge0 .
\]
Take $\xi_i=-r_i$ for $i\ge2$ and $x\ge\max_{i\ge2}r_i$. Then $h=1/2$ and $y_i=\max\{-r_i/2,s'\}$, so the bounds in~\eqref{eq flip} are realized simultaneously without changing $\|\boldsymbol\xi\|_p$.
\end{proof}

For $0<p\le1$ we include the case $n=3$ and determine all extremizers.

\begin{thm}\label{thm 6-1}
For $n\ge3$ and $0<p\le1$,
\[
 \C_{S_n,p}=\left[2^{-p}+(n-2)\left(\frac{n-2}{2n}\right)^p\right]^{1/p}.
\]
The real extremizers take a value $b$ on one leaf and a common value $a$ elsewhere, where $ab\ge0$ and $|a|<|b|$.
\end{thm}
\begin{proof}
A leaf indicator gives the stated ratio, which exceeds $1/2$. By Lemma~\ref{lem 6-1} it suffices to consider~\eqref{eq flip}. Using its second bound and subadditivity gives
\[
 \sum_i\eta_i^p\le 2^{-p}+(n-2)\left(\frac{n-2}{2n}\right)^p
             +\frac{n-2}{n^p}\sum_{i=2}^{n-1}r_i^p .
\]
The coefficient of $\sum_{i\ge2}r_i^p$ is at most the second term for $n\ge4$ and less than the first for $n=3$. Dividing by $1+\sum_{i\ge2}r_i^p$ proves the bound, with equality precisely when all $r_i=0$. Translation, scaling and Lemma~\ref{lem 2-1} give the stated extremizers.
\end{proof}

For $1<p<\infty$ and $t\ge0$, let
\[
 \varphi(t)=\min\left\{\frac{1+t}{2},\frac{(n-2)(1+2t)}{2n}\right\},\qquad
 \mathcal R_p(t)=
 \left(\frac{2^{-p}+(n-2)\varphi(t)^p}{1+(n-2)t^p}\right)^{1/p}.
\]

\Needspace{9\baselineskip}
\begin{thm}\label{thm 6-2}
For $n\ge3$ and $1<p<\infty$, $\mathcal R_p$ has a unique maximizer $t_p>0$, and
\[
 \C_{S_n,p}=\mathcal R_p(t_p)=\max_{t\ge0}\mathcal R_p(t).
\]
A real function attains this constant precisely when there are a leaf $\ell$ and real numbers $a,b$ with $ab\ge0$ and $|a|<|b|$ such that
\[
 f(\ell)=b,\qquad f(0)=\frac{a+t_p b}{1+t_p},\qquad
 f|_{V\setminus\{0,\ell\}}\equiv a.
\]
\end{thm}
\begin{proof}
A leaf indicator gives $\mathcal R_p(0)>1/2$, so any nonnegative extremizer satisfies~\eqref{eq flip} after normalization. Choose $t\ge0$ so that $(n-2)t^p=\sum_{i\ge2}r_i^p$. The two terms in~\eqref{eq flip} give, by Minkowski's inequality and the power-mean inequality, respectively,
\begin{align*}
 \left(\frac{\sum_{i\ge2}\eta_i^p}{n-2}\right)^{1/p}
 &\le\frac12\left(\frac{\sum_{i\ge2}(1+r_i)^p}{n-2}\right)^{1/p}
 \le\frac{1+t}{2},\\
 \left(\frac{\sum_{i\ge2}\eta_i^p}{n-2}\right)^{1/p}
 &\le\frac{n-2}{2n}+\frac1n\sum_{i\ge2}r_i
 \le\frac{(n-2)(1+2t)}{2n}.
\end{align*}
For unequal $r_i$ both last inequalities are strict, by strict convexity. Since the denominator is unchanged, the ratio is at most $\mathcal R_p(t)$, with equality possible only for $r_i=t$ for every $i\ge2$.

Conversely, take values $1+t$ on leaf $1$, $t$ at the center and zero on all other leaves. The maximal values are $1+t$, $t+1/2$ and $\max\{t/2,(1+2t)/n\}$, respectively. Thus the drops are $1/2$ on the first edge and $\varphi(t)$ on every other edge. This gives $\mathcal R_p(t)$ for each $t$.

For uniqueness, differentiate on each interval where $\varphi(t)=A+Bt$ to obtain
\[
 \frac{(1+(n-2)t^p)^2}{p(n-2)\varphi(t)^{p-1}}\,(\mathcal R_p^p)'(t)
 =B-(n-2)At^{p-1}-2^{-p}\left(\frac{t}{A+Bt}\right)^{p-1}.
\]
The right side is strictly decreasing since $A,B>0$. For $n\le4$ the second term in $\varphi$ is always smaller. For $n>4$ the slope drops from $(n-2)/n$ to $1/2$ at $t=2/(n-4)$. Since $\varphi$ is continuous there, the right side decreases at the switch by
\[
 \left(\frac{n-2}n-\frac12\right)(1+(n-2)t^p)>0 .
\]
Starting positive, the expression tends to $-\infty$. Thus $\mathcal R_p$ increases strictly up to a unique maximum and then decreases strictly. The maximum occurs at a zero of the derivative or at the switch.

Equality requires $r_i=t_p>0$ for all $i\ge2$. If $\xi_i=t_p$ for one such $i$, the number $s'$ in Lemma~\ref{lem 6-1} is strictly below $s$. For $y_i<h$ we have
$y_i\ge t_p>-t_p/2$ and $y_i\ge s>s'$, so both bounds in~\eqref{eq flip} are strict.
For $y_i\ge h$ we have $\eta_i\le t_p/2<\varphi(t_p)$.
Indeed $n-2+(n-4)t_p>0$ for $n\ge4$, and for $n=3$ the condition $s=(1+t_p)/3<1/2$ gives $t_p<1/2$.
Thus $\xi_i=-t_p$ for every $i\ge2$.

Undoing the normalization gives $f(0)-a=t_p(b-f(0))$ for nonnegative functions. The center has positive modulus, so Lemma~\ref{lem 2-1} forces all nonzero values of a real extremizer to have its sign. This proves the characterization in both directions.
\end{proof}

\Needspace{6\baselineskip}
\begin{cor}\label{cor star2}
Let $n\ge3$ and $A=(n-1)/4-(n-2)/n^2$. Then
\[
 \C_{S_n,2}^2=\frac{A+\sqrt{A^2-(n-2)^2/n^2}}2,\qquad
 t_2=\frac{(n-2)^2}{2(n^2\C_{S_n,2}^2-(n-2)^2)} .
\]
\end{cor}
\begin{proof}
For $n>4$ the derivative test at $2/(n-4)$ is already negative on the first active portion, since $(n-2)/n-(n-2)^2/[n(n-4)]<0$. Thus for all $n$ the maximum uses $\varphi(t)=(n-2)(1+2t)/(2n)$. With $z=\sqrt{n-2}\,t$, the squared ratio is the Rayleigh quotient at $(1,z)$ of
\[
 \begin{pmatrix}
 1/4+(n-2)^3/(4n^2)&(n-2)^{5/2}/(2n^2)\\
 (n-2)^{5/2}/(2n^2)&(n-2)^2/n^2
 \end{pmatrix}.
\]
Its positive off-diagonal entry gives a positive maximizing direction. Its trace is $A$ and determinant $(n-2)^2/(4n^2)$. The larger eigenvalue and the second row of the eigenvector equation give the two formulas.
\end{proof}

\Needspace{6\baselineskip}
For $p=\infty$ it suffices to estimate a single edge difference.
\begin{thm}\label{thm 6-4}
For $n\ge3$,
\[
 \C_{S_n,\infty}=
 \begin{cases}
  1/2,& n=3,\\
  3/4,& n=4,\\
  9/10,& n=5,\\
  1,& n\ge6.
 \end{cases}
\]
Let $f$ be real and $L=\Var_\infty(f)>0$. For $n=3$ equality holds precisely when an edge has endpoint moduli $u>v$ with $u-v=L$ and the remaining modulus is at most $(u+v)/2$.

For $n\ge4$ equality holds precisely when $f(0)=(a+b)/2$ for some $ab\ge0$, $|a|<|b|$, both $a,b$ occur on the leaves, and the following condition holds. If $4\le n\le6$, exactly one leaf has value $b$ and all others have value $a$. If $n\ge7$, all leaf values lie between $a$ and $b$ and
\[
 \sum_{i=1}^{n-1}\frac{f(i)-a}{b-a}\le\frac{n-2}{4}.
\]
\end{thm}
\begin{proof}
For $n=3$ a ball giving the larger value on an edge of strict drop is a singleton or the other edge. In the singleton case, writing $u,v$ for the moduli in decreasing order on the edge, comparison with their average gives a drop at most $(u-v)/2\le L/2$. Equality requires $u-v=L$ and the whole-graph average at most $(u+v)/2$, exactly the stated condition on the third modulus. Conversely these conditions ensure that no other average at the lower vertex exceeds $(u+v)/2$. In the two-point case write $x,y,z$ for the moduli in path order from the lower vertex. The drop is at most
\[
 \frac{y+z}{2}-\frac{x+y+z}{3}=\frac{2(y-x)+(z-y)}6\le L/2 .
\]
Equality forces $y-x=z-y=L$, so the edge with moduli $z,y$ meets the criterion. A leaf indicator attains $1/2$.

For $n\ge4$ take $f\ge0$ and normalize $L=1$. The cases $h=0$ and $h=s$ give at most $1/2$, as does any rise from the center. In the remaining case label a highest leaf by $1$. Using $|\xi_i|\le1$ in~\eqref{eq star}, a drop to a leaf $i$ satisfies
\[
 h-y_i\le\min\{1,h-s\},\qquad
 h-s=\frac{n-2}{2n}\xi_1-\frac1n\sum_{j\ne1}\xi_j
 \le\frac{3(n-2)}{2n}.
\]
Taking $\xi_1=1$ and all other increments $-1$ attains the smaller of these bounds. Call this value $C$.

If $C<1$, equality requires $\xi_1=1$ and all remaining increments $-1$ by the last sum. If $C=1$, equality requires $h=1/2$, $y_i=-1/2$, so $\xi_1=1$, $\xi_i=-1$ and $s\le-1/2$. Conversely these conditions give a drop of one. In either case the normalized conditions are
\[
 \max_i\xi_i=1,\qquad\min_i\xi_i=-1,\qquad
 \sum_i\xi_i\le n(1/2-C).
\]
Return to the original scale and write $a=f(0)-L$, $b=f(0)+L$. Then
\[
 \sum_{i=1}^{n-1}\frac{f(i)-a}{b-a}
 =\frac{n-1}2+\frac1{2L}\sum_{i=1}^{n-1}\xi_i
 \le\frac{n-1}2+\frac n2(1/2-C)
 =\begin{cases}
 1,&4\le n\le6,\\
 (n-2)/4,&n\ge7 .
 \end{cases}
\]
At least one fraction equals one. Thus when $4\le n\le6$, all others vanish. Conversely the stated leaf conditions give exactly the normalized bounds.

For a real extremizer $\Var_\infty(|f|)=L$ by Lemma~\ref{lem 2-1} and the positivity of the constant. In particular $|f(0)|\ge L$ for $n\ge4$, so any nonzero leaf of opposite sign would give a difference greater than $L$. Restoring the common sign leaves the fractions unchanged.
\end{proof}

\begin{rem}
At order three, $K_3$ and $S_3$ exhaust the possibilities. Theorem~\ref{thm 6-1} gives $\C_{S_3,p}>2/3$ for $p<1$ and equality at one. For $1<p<\infty$ the two drops in the profile of Theorem~\ref{thm 6-2} are $1/2$ and $(1+2t)/6$. Convexity gives
\[
 2^{-p}+((1+2t)/6)^p\le 2^{1-p}(2/3+t^p/3)
 < (2/3)^p(1+t^p).
\]
Thus the order reverses for $p>1$, including infinity.

For $n\ge4$ the star never minimizes $\C_{G,p}$. At $p\le1$ Theorem~\ref{thm 6-1} gives at least one. At $p>1$ the profile $t=1$ gives the power mean of $1/2$ and $n-2$ copies of $\varphi(1)$. Its arithmetic mean is at least $(n-1)/n$ for $n\ge5$ and $2/3$ for $n=4$, with strict increase in the exponent. Compare with $K_n$ and $J_4$.
For $n\ge4$ and $1\le p\le\infty$, $K_n$ does not minimize either. For even $n$ use Theorem~\ref{thm 5-1}. For odd $n$ adjoin a universal vertex $o$ to $J_{n-1}$ and call the resulting graph $G$.

Take $f\ge0$, $g=\M f$ and choose $a\ne o$ minimizing $f$ off $o$. The nonsingleton balls are $V$ and $V\setminus\{i\}$ for $i\ne o$. Thus the largest nonsingleton average off $a$ is $b=\max\{m_f,(\sigma_f-f_a)/(n-1)\}$. A descent from a vertex where $g_i>f_i$ can only end at $a$ and has size $\eta=(b-g_a)_+$.

For $i\ne o$ let $A_i=\sum_{w\sim i}(f_i-f_w)_+/(n-1)$. If $g_i=f_i$, the ball $B_G(i,1)$ bounds every descent by $A_i$ as in \eqref{eq Jdrop}. For $i\sim a$ the ball omitting $i$ gives $\eta\le(f_i-f_a)/(n-1)\le A_i$, so the bound holds also when $g_i>f_i$.

Suppose $p<\infty$. If $g_o>f_o$, choose $i\sim a$ with $i\ne o$. For $j\sim i$, $j\ne a$, we have $(g_i-g_j)_+\le A_i-\eta$. Indeed this is immediate if $g_i>f_i$. Otherwise $g_j\ge b$ and the average on $B_G(i,1)$ is at most $g_a$. Hence
\[
 \sum_{j\sim i}(g_i-g_j)_+^p+(g_o-g_a)_+^p
 \le A_i^p+(n-3)(A_i-\eta)^p+\eta^p\le(n-2)A_i^p .
\]
If $g_o=f_o$, use the ball omitting $j^*$ at each $j\ne o$. Convexity gives
\[
 (g_o-g_j)_+^p\le\frac{(n-2)^{p-1}}{(n-1)^p}
 \sum_{w\notin\{o,j^*\}}(f_o-f_w)_+^p .
\]
Each $w\ne o$ occurs $n-2$ times. Summing in either case and applying convexity to the $A_i$ gives $\Var_p(g)\le (n-2)\Var_p(f)/(n-1)$. Taking $p\to\infty$ gives the same bound. Since $(n-2)/(n-1)<\C_{K_n,p}$ by \eqref{eq:complete-known}, the claim follows.
\end{rem}

\section{Sharp constants on path graphs}\label{sec 7}
Number the vertices of $P_n$ from $1$ to $n$. The balls are the initial and terminal intervals and all intervals of odd cardinality. Since $P_2=K_2$ and $P_3=S_3$, we take $n\ge4$ throughout this section.

Fix $0<p\le1$. A step equal to one on $[1,k]$ and zero elsewhere has maximal value $k/i$ at each $i>k$. Indeed every interval reaching $i$ from the first $k$ vertices contains at least $i-k$ zeros and $[1,i]$ realizes the bound. For $1\le k\le n$ let
\[
 H_k=\sum_{j=k}^{n-1}\left(\frac{k}{j(j+1)}\right)^p,\qquad
 W_k=\max_{k\le j\le n}H_j,\qquad H=W_1.
\]
Thus $H_n=0$ and $H_k$ is the sum of the $p$th powers of the drops of the maximal function of this step. The following lemma allows the length of the averaging interval to change as one moves down the path.

\Needspace{9\baselineskip}
\begin{lem}\label{lem step}
For $n\ge4$ and $0<p\le1$, the maximum of $H_k$ occurs at one index or at two consecutive indices. For $1\le \ell<r\le n$ and $1/r\le t\le1/(\ell+1)$,
\begin{equation}\label{eq step-next}
 t^p+(1-t)^p W_r\le W_\ell ,
\end{equation}
with equality only if $t=1/r$. Moreover, writing $L_1=0$ and $L_\ell=p(\ell-1)^{1-p}$ for $\ell\ge2$, we have
\begin{equation}\label{eq step-cost}
 pW_\ell+(1-p)L_\ell\le H .
\end{equation}
\end{lem}
\begin{proof}
For $2\le j\le n$ let $A_j=(j^p-(j-1)^p)^{-1}$. Separating the first term gives
\begin{equation}\label{eq step-back}
 H_{j-1}=j^{-p}+(1-1/j)^p H_j
       =H_j+[1-(1-1/j)^p](A_j-H_j).
\end{equation}
For $p<1$ the $A_j$ increase strictly. If $H_{j-1}\ge H_j$ and $j<n$, then
$H_j\le A_j<A_{j+1}$, so the same identity gives $H_j>H_{j+1}$.
For $p=1$ we have $H_j=1-j/n$. This proves the assertion about the maximum.

We shall use
\[
 A_j\ge (j+1)^{1-p},\qquad A_j\ge (j-1)^{1-p}/p .
\]
The second bound follows by concavity. For the first, the derivative in $p$ of
$(j/(j+1))^p-((j-1)/(j+1))^p$ is positive. Indeed $(j/(j-1))^p\le j/(j-1)$ and
\[
 (j-1)\log\frac j{j-1}\ge\frac{j-1}j\ge\frac1j>\log\frac{j+1}j .
\]
Evaluating the difference at $p=1$ proves the bound.

Let $d=\lceil 1/t\rceil$. Then $\ell<d\le r$ and $1/d\le t<1/(d-1)$.
The left side of~\eqref{eq step-next} is at most $F(t)=t^p+(1-t)^pW_d$.
If $W_d>H_d$, the first part of the proof gives $H_{d+1}>H_d$, so
$W_d\ge H_{d+1}>A_{d+1}\ge A_d$. Consequently $F(1/d)<W_d$ and $F'(1/d)<0$.
Concavity gives $F(t)<W_d\le W_\ell$.

Suppose $W_d=H_d$. By~\eqref{eq step-back},
\[
 F(1/d)=H_{d-1}\le W_\ell,\qquad
 F'(1/d)=\frac{pd}{d-1}(d^{1-p}-H_{d-1}).
\]
If $t=1/d$ and $r>d$, either $W_r<H_d$ or $H_d=H_{d+1}$. In the latter case
$H_{d-1}<H_d$, so the inequality is strict in both cases.

If $t>1/d$, then $d\ge\ell+2$. A nonpositive derivative at $1/d$ gives
$F(t)<H_{d-1}$ by strict concavity (for $p=1$ the derivative is positive).
Otherwise $A_{d-1}\ge d^{1-p}>H_{d-1}$. The tangent line at $1/d$ gives
\[
 F(t)-H_{d-1}
 <\frac{p}{(d-1)^2}(A_{d-1}-H_{d-1})
 \le H_{d-2}-H_{d-1},
\]
where we used $1-(1-1/(d-1))^p\ge p/(d-1)$ in~\eqref{eq step-back}.
Since $H_{d-2}\le W_\ell$, this proves~\eqref{eq step-next} with the stated strictness.

For~\eqref{eq step-cost} it suffices to consider $L_\ell>H$. Then $\ell\ge2$ and
$A_\ell\ge L_\ell>H_\ell$, so $H_{\ell-1}>H_\ell$ and $W_\ell=H_\ell$.
Take $k=\lfloor\ell/2\rfloor$. For $k<j\le\ell$,
\[
 A_j\ge\frac{k^{1-p}}p\ge\frac{2^{p-1}}{p^2}L_\ell\ge L_\ell ,
\]
since $2k\ge\ell-1$ and $2^{p-1}\ge1+(p-1)\log2\ge p$.
In~\eqref{eq step-back} the coefficient of $H_j$ is $((j-1)/j)^p$.
The product of these coefficients from $k+1$ to $\ell$ is $(k/\ell)^p$. Thus
\begin{align*}
 H-W_\ell&\ge H_k-H_\ell
 \ge [1-(k/\ell)^p]\left(\frac{2^{p-1}}{p^2}L_\ell-W_\ell\right)\\
 &\ge\frac{2^p-1}{2p^2}(L_\ell-W_\ell)\ge(1-p)(L_\ell-W_\ell).
\end{align*}
The last inequality follows from $2^p-1\ge p\log2$ and $2p(1-p)\le1/2<\log2$.
\end{proof}

\begin{thm}\label{thm 7-1}
For $n\ge4$ and $0<p\le1$,
\[
 \C_{P_n,p}^p=\max_{1\le k<n}
 \sum_{i=k}^{n-1}\left(\frac{k}{i(i+1)}\right)^p .
\]
Up to reflection, a real function is an extremizer if and only if there are $a,b\in\R$ with $ab\ge0$, $|a|<|b|$ and an index $k$ maximizing $H_k$ such that
\[
 f(i)=
 \begin{cases}b,&1\le i\le k,\\ a,&k<i\le n.\end{cases}
\]
There are at most two such indices and they are consecutive if distinct. In particular, for $p=1$ we have $\C_{P_n,1}=(n-1)/n$ and $k=1$.
\end{thm}
\begin{proof}
The steps above give the lower bound. For the converse let $f\ge0$ and $g=\M f$.
Split the path into monotone portions as in~\cite{BCHKP,BCHP}.
A peak is a maximal constant interval of $g$ higher than its neighbors.
On a peak $g=f$. Indeed a ball giving that value cannot cross either lower neighbor, and its average equals the upper bound for $f$ throughout the peak.

Let $a$ be the first vertex of a peak followed by a drop and $b$ the first vertex of the next minimum interval, possibly at the endpoint. Thus $g$ is nonincreasing on $[a,b]$ and $g_{b-1}>g_b$.
For $v=\min(b+1,n)$ we prove
\begin{equation}\label{eq arm}
 \sum_{i=a}^{b-1}(g_i-g_{i+1})^p\le H\sum_{i=a}^{v-1}(f_i-f_{i+1})_+^p .
\end{equation}
The extra vertex allows us to extend an interval of even length to a ball.
Let $x_i=f_i$ for $i\le b$, and $x_v=\min(f_b,f_v)$ if $v=b+1$.
Consider all intervals starting at or before $a$, including those of even length. For $a\le i\le v$ let
\[
 F_i=\max_{1\le j\le a}\frac1{i-j+1}\sum_{k=j}^i x_k.
\]
We have $F_a=g_a=f_a$. Indeed $[j,a]$ is a ball or $[j,a-1]$ is a ball with average at most $g_{a-1}\le g_a$. At the other end $F_v\le g_b$. If $b=n$, every terminal interval is a ball. Otherwise one of $[j,b]$ and $[j,b+1]$ is a ball through $b$, and $x_{b+1}\le f_b\le g_b$.

We also have $F_i\ge g_i$ for $a\le i<b$. To see this, consider the successive constant intervals $[s,t]$ of $g$ in $[a,b-1]$, of height $h$.
It suffices to prove $F_t\ge h$, since deleting final values at most $h$ preserves this lower bound.
If $f=h$ throughout $[s,t]$, extend an interval attaining $F_{s-1}$, or start at $a$ if $s=a$.

Otherwise let $i$ be the last index in $[s,t]$ with $f_i<h$.
A ball realizing $g_i$ cannot pass $t$ since $g_{t+1}<h$. It must start at some $j<s$ to have average $h$. Extending it to $t$ adds only values $h$. If $j>a$, prepend an interval attaining $F_{j-1}\ge h$ by induction. This proves the comparison.

Choose an interval attaining $F_i$, of length $\ell_i$. For $a\le i<b$,
$x_{i+1}\le g_{i+1}\le g_i\le F_i$.
Appending $x_{i+1}$ to any candidate interval therefore gives $F_i\ge F_{i+1}\ge x_{i+1}$. In particular $F_b\ge f_b$. If $v=b+1$, repeat the argument with $x_v\le f_b\le\min\{F_b,g_b\}$.
For $a\le i\le v$, let $z_i=F_i-x_i$. For $a\le i\le b$, let $e_i=(F_i-g_i)_+$. If $b<n$, set $e_{b+1}=0$.
Then $0\le e_i\le z_i$ and $e_v=0$ also when $v=b=n$. For $a\le i<b$, we have $F_i-e_i=g_i$, while at $b$,
\[
 g_b\ge F_b-e_b\ge F_v.
\]
Hence $d_i=(F_i-e_i)-(F_{i+1}-e_{i+1})$ is nonnegative and dominates the drop of $g$ for $i<b$.

Fix $i<v$ and let $\ell=\ell_i$, $r=\ell_{i+1}$ and $A=F_i-x_{i+1}$.
Extending the first interval by one vertex and deleting the last vertex of the second yield
\[
 F_i-\frac A{\ell+1}\le F_{i+1}\le\frac{(r-1)F_i+x_{i+1}}r=F_i-\frac Ar .
\]
If $A>0$, we can therefore write
\[
 F_i-F_{i+1}=tA,\qquad z_{i+1}=(1-t)A,\qquad 1/r\le t\le1/(\ell+1).
\]
Equality $t=1/r$ means that the shortened interval attains $F_i$.

To account for the excess $e_i$ of the interval average over the ball average, let
$B_i=W_{\ell_i}z_i^p-L_{\ell_i}z_i^{p-1}e_i$, with $B_i=0$ if $z_i=0$. We claim
\begin{equation}\label{eq step-sum}
 d_i^p+B_{i+1}\le B_i+H(x_i-x_{i+1})_+^p.
\end{equation}
For $A=0$, $F_i=F_{i+1}=x_{i+1}\le g_i$, so $e_i=e_{i+1}=z_{i+1}=d_i=0$ and $B_i\ge0$.
For $A>0$, use the tangent inequality at $tA$ and the bounds on $t$,
\[
 d_i^p\le(tA)^p+p(tA)^{p-1}(e_{i+1}-e_i),\qquad
 L_\ell A^{p-1}\le p(tA)^{p-1}\le L_r z_{i+1}^{p-1}.
\]
Indeed $1/t\ge\ell+1$ and $(1-t)/t\le r-1$.
Adding $B_{i+1}$ cancels the positive error term and~\eqref{eq step-next} gives
\[
 d_i^p+B_{i+1}
 \le [t^p+(1-t)^pW_r]A^p-L_\ell A^{p-1}e_i
 \le W_\ell A^p-L_\ell A^{p-1}e_i .
\]
For $0<A\le z_i$ this is at most $B_i$ since $A^{p-1}\ge z_i^{p-1}$.
For $A>z_i$ let $u=z_i/A$. Using $e_i\le z_i$, we obtain
\[
 \frac{d_i^p+B_{i+1}-B_i}{A^p}
 \le W_\ell(1-u^p)+L_\ell(u^p-u)\le H(1-u)\le H(1-u)^p .
\]
The two weights sum to $1-u$. If $L_\ell\le W_\ell$, use $W_\ell\le H$.
Otherwise $1-u^p\ge p(1-u)$ and~\eqref{eq step-cost} give the middle inequality.
As $A-z_i=x_i-x_{i+1}$, this proves~\eqref{eq step-sum}.

Since $B_a=0$ and $B_v=W_{\ell_v}z_v^p\ge0$, summation gives
\[
 \sum_{i=a}^{b-1}(g_i-g_{i+1})^p\le\sum_{i=a}^{v-1}d_i^p
 \le H\sum_{i=a}^{v-1}(x_i-x_{i+1})_+^p-B_v .
\]
Replacing $x_v$ by $f_v$ leaves the last positive part unchanged. This proves~\eqref{eq arm}.

Successive decreasing portions use disjoint edge sets even after extension to $v$, since the next peak starts no earlier than $b+1$. Reflecting the argument for increasing portions uses only $(f_{i+1}-f_i)_+^p$. On each edge at most one positive part is nonzero. Adding gives $\Var_p(g)^p\le H\Var_p(f)^p$.

Equality in the full estimate forces equality in~\eqref{eq arm} and~\eqref{eq step-sum} at every step.
If $x_{i+1}>x_i$, then $A<z_i$ and the comparison with $B_i$ is strict since $W_\ell>0$.
If $x_{i+1}<x_i$, then $A>z_i$ and necessarily $z_i=0$.
Indeed, for $0<u<1$ and $p<1$ we have $1-u<(1-u)^p$.
For $p=1$ and $z_i>0$ we have $\ell\ge2$ and $W_\ell=1-\ell/n<H$, again giving strictness.

\looseness=-1 There must be a decrease of $x$ since $g_a>g_b$. After the first decrease,
$z_{i+1}=(1-t)A>0$. As $x$ cannot increase, $A\ge z_i$ at each step, so $z$ stays positive.
A second decrease is therefore impossible.

Equality also forces $B_v=0$. Since $z_v>0$ and $W_j>0$ for $j<n$, the final interval has length $n$. Hence $v=n$ and it starts at $1$.
For $A>0$, equality in~\eqref{eq step-next} forces $t=1/r$. For $A=0$, the last value equals the average.
In either case removing the last vertex leaves a maximizing interval at the preceding step.
The choices of maximizing intervals were arbitrary. Applying this successively gives
$F_a=a^{-1}\sum_{i=1}^a f_i$.
If $a>1$, the ball $[1,a]$ gives $g_{a-1}\ge F_a=g_a$, a contradiction.

Thus any peak followed by a drop starts at $1$, and the next minimum starts at $b\ge n-1$.
By reflection a peak preceded by a rise ends at $n$, and the preceding minimum ends at or before $2$.
There is no interior peak. Two endpoint peaks would require $n-1\le2$, also impossible.
Up to reflection $g$ is therefore nonincreasing.
Any rise of $f$ would contribute to $\Var_p(f)^p$ but not to~\eqref{eq arm}.
Hence $f$ is a step, and its quotient to the power $p$ is $H_k$.
This forces $H_k=H$. Lemma~\ref{lem 2-1} gives the sign condition and the converse.
\end{proof}

We conclude with the sharp estimate for $p=\infty$.
\begin{thm}\label{thm 7-2}
For $n\ge4$, $\C_{P_n,\infty}=2/3$. Let $f$ be a nonconstant real function and $L=\Var_\infty(f)$. Then $f$ attains this constant if and only if there are adjacent interior vertices $v,y$ such that
\[
 |f(v-1)|=|f(v+1)|=|f(v)|-L
\]
and, for every $I\in\mathcal B(P_n)$ containing $y$,
\[
 \frac1{|I|}\sum_{j\in I}|f(j)|\le |f(v)|-\frac{2L}3.
\]
\end{thm}
\begin{proof}
Let $h=|f|$ and $g=\M f$. Suppose $g(v)>g(y)$ on an edge. A maximizing ball at $v$ omits $y$ and ends at $v$ on that side. Label its $k$ values $h_1,\ldots,h_k$ in order towards $v$, and let $h_{k+1}=h(y)$.

If the ball touches the opposite endpoint or $y$ is an endpoint, adjoining $y$ gives another ball. As in the one-sided comparison on $\mathbb Z$ in~\cite{GRM2}, subtract the two averages and telescope to get
\[
 g(v)-g(y)\le\frac{\sum_{j=1}^k(h_j-h_{k+1})}{k(k+1)}
 =\frac{\sum_{j=1}^k j(h_j-h_{j+1})}{k(k+1)}
 \le\frac L2 .
\]

Otherwise $k$ is odd. Enlarge the ball at both ends, writing $h_0$ for the new value opposite $y$. The drop is at most
\[
 \frac{2\sum_{j=1}^k h_j-k(h_0+h_{k+1})}{k(k+2)}
 =\frac{\sum_{j=0}^k(k-2j)(h_{j+1}-h_j)}{k(k+2)}
 \le\frac{(k+1)^2 L}{2k(k+2)}\le\frac{2L}{3}.
\]
Here $|h_{j+1}-h_j|\le L$, and the coefficients have absolute values $1,3,\ldots,k$ each twice.

Since $(k+1)^2/[2k(k+2)]=1/2+1/[2k(k+2)]$, equality requires $k=1$ with both $v,y$ interior. Then $g(v)=|f(v)|$. The three-point ball at $v$ gives
\[
 g(y)\ge\frac{|f(v-1)|+|f(v)|+|f(v+1)|}{3}\ge |f(v)|-\frac{2L}{3}.
\]
Equality throughout gives the bound on every ball through $y$ and forces both neighbors of $v$ to have modulus $|f(v)|-L$.

Conversely the stated conditions give $g(y)=|f(v)|-2L/3$ and $g(v)\ge |f(v)|$. The upper bound forces equality. The point mass $\delta_v$ meets the conditions, since the smallest ball through $v,y$ has size three.
\end{proof}

\hypersetup{urlcolor=black}

\end{document}